%% file: main.tex
\documentclass[11pt,a4paper]{article}
\input{layout}
\begin{document}
\input{intro}
\input{patterns}
\input{structure}
\input{switch}
\input{expansion}
\input{critical}
\input{roots}
\input{references}
\end{document}

%% file: layout.tex
\usepackage{lmodern,amsmath,amssymb,amsthm,booktabs,array,tikz}
\usetikzlibrary{arrows.meta}
\usepackage[a4paper,textwidth=158mm,textheight=242mm,top=25mm,headheight=16pt,headsep=12pt,footskip=25pt]{geometry}
\definecolor{link}{RGB}{26,70,85}
\usepackage[unicode,bookmarksnumbered=true,colorlinks=true,linkcolor=link,citecolor=link,urlcolor=link,breaklinks=true]{hyperref}
\newcommand{\papername}{An Asymptotic Expansion for the Number of Labelled Partial Orders}
\hypersetup{pdftitle={\papername},pdfauthor={Lim Li},pdfsubject={Asymptotic enumeration of labelled partial orders and preorders},pdfdisplaydoctitle=true}
\newtheorem{theorem}{Theorem}[section]
\newtheorem{lemma}[theorem]{Lemma}
\newtheorem{proposition}[theorem]{Proposition}
\newtheorem{corollary}[theorem]{Corollary}
\numberwithin{equation}{section}
\newcommand{\PP}{\mathcal P}
\newcommand{\GG}{\mathcal G}
\newcommand{\RR}{\mathcal R}
\newcommand{\EE}{\mathbb E}
\newcommand{\epsn}{\mathcal E_n}
\newcommand{\stir}[2]{\genfrac{\{} {\}}{0pt}{}{#1}{#2}}
\newcommand{\sect}[2]{\section{#1}\markboth{#2}{#2}}
\newcommand{\stephead}[1]{\par\smallskip\noindent\emph{#1.}\enspace}
\makeatletter
\def\ps@article{\def\@oddhead{\vbox{\hbox to\textwidth{\small\color{black!75}Lim Li\hfil\rightmark}\vskip 3pt\hrule height .35pt}}\let\@evenhead\@oddhead\def\@oddfoot{\hfil\small\thepage\hfil}\let\@evenfoot\@oddfoot}
\renewcommand{\section}{\@startsection{section}{1}{0pt}{-15pt plus -3pt minus -2pt}{8pt}{\large\bfseries\raggedright}}
\renewcommand{\subsection}{\@startsection{subsection}{2}{0pt}{-11pt plus -2pt minus -1pt}{5pt}{\normalsize\bfseries\raggedright}}
\makeatother
\AtBeginDocument{\setlength{\abovedisplayskip}{7pt plus 2pt minus 2pt}\setlength{\belowdisplayskip}{7pt plus 2pt minus 2pt}}

%% file: intro.tex
\thispagestyle{plain}
\begin{center}
{\fontsize{19pt}{23pt}\selectfont\bfseries An Asymptotic Expansion for the Number\\[1pt]of Labelled Partial Orders\par}
\vspace{10pt}
{\large Lim Li\par}
\vspace{3pt}
{\small Independent researcher\qquad\href{mailto:lim813527@gmail.com}{lim813527@gmail.com}\par}
\end{center}
\begingroup\small
\noindent\textbf{Abstract.}\enspace
Let $P(n)$ and $T(n)$ denote the numbers of partial orders and preorders, respectively, on $n$ labelled points, and let $F(n)$ count three-layer representations. We give explicit binomial sums $D_j(n)$ such that, for $Z\in\{P,T\}$ and every fixed integer $r\ge0$, as $n\to\infty$,
\[
 Z(n)-F(n)-\sum_{j=1}^{r}D_j(n)\sim D_{r+1}(n).
\]
For $j\ge4$, $D_j(n)$ counts representations whose internal graph is a star with $j$ leaves. Moving the centre of a star across a bipartition preserves the poset but can change the number of leaves. We use this switch to show that the least $r$ for which the partial sum reaches or exceeds $Z(n)$ is $\lceil L-\log_2 L-3/2+o(1)\rceil$, where $L=\log_2(n+1)$. By classifying internal graphs according to the proportion of their vertex subsets that are independent, we obtain an untruncated formula with relative error $O(2^{-2n/3})$. We also derive an expansion for the number of posets with a prescribed set of maximal elements and determine the limiting distribution of the fraction of points incomparable with a fixed point in a random poset.\par
\smallskip\noindent\textbf{Keywords.}\enspace Labelled posets; preorders; asymptotic enumeration; three layers; truncation error.\par
\endgroup

\sect{Introduction}{Introduction}\label{sec:intro}
Let $\PP_n$ be the set of partial orders on $[n]=\{1,\ldots,n\}$, and write $P(n)=|\PP_n|$. We count distinct relations separately, even when the resulting posets are isomorphic. A preorder is a reflexive, transitive binary relation. Write $T(n)$ for the number of preorders on $[n]$. On a finite set, topologies correspond bijectively to their specialisation preorders, with the open sets given by the up-sets. Thus $T(n)$ also counts topologies on $[n]$, and $P(n)$ counts the $T_0$ topologies. We use strict order notation for comparisons between distinct points.

\stephead{From two layers to three}
Chatterji~\cite{chatterji} used closure operators to bound the numbers of topologies and $T_0$ topologies on a finite set. In the language of posets, a count of orders of height at most two already explains the quadratic term in $\log_2 P(n)$. Choose the set of $a$ minimal elements. For each remaining point, independently choose a nonempty subset of the minimal elements as its full set of predecessors. The order determines its minimal elements, so this construction counts each such order once. Conversely, a linear extension together with the set of unordered comparable pairs determines any poset. Thus
\[
 1+\sum_{a=1}^{n-1}\binom na(2^a-1)^{n-a}\le P(n)\le n!\,2^{\binom n2}.
\]
The initial $1$ counts the antichain. Taking $a$ nearest to $n/2$ gives $\log_2 P(n)\ge n^2/4+n-O(\log n)$. Kleitman and Rothschild~\cite{kr70} proved that $\log_2 P(n)\sim\log_2 T(n)\sim n^2/4$. They subsequently determined the linear term for partial orders~\cite{kr}:
\[
 \log_2 P(n)=\frac{n^2}{4}+\frac{3n}{2}+O(\log n).
\]

The extra $n/2$ in the linear term has a structural explanation. Kleitman and Rothschild~\cite{kr} proved that almost every labelled poset has a three-layer representation with bottom, middle and top layers of sizes $n/4+o(n)$, $n/2+o(n)$ and $n/4+o(n)$, respectively. Each layer is an antichain. Every bottom point lies below every top point. Comparisons between adjacent layers may be chosen independently, with all comparisons directed upwards.

In counting representations we allow empty layers and impose no restrictions on their sizes. If the middle layer has size $k$, each remaining point can lie in either the bottom or the top layer and has $2^k$ choices of comparisons with the middle layer. The choice of layers alone gives a factor of $2^{n-k}$, contributing $n/2+O(1)$ to the logarithm when $k=n/2+O(1)$. Summing over the middle layer gives the number of representations:
\begin{equation}\label{eq:F}
 F(n)=\sum_{k=0}^n\binom nk 2^{(k+1)(n-k)}.
\end{equation}
Davison~\cite{davison} determined the logarithmic term and the two constants that depend on the parity of $n$. Writing these constants as $c_0,c_1$, we have
\[
 \log_2 P(n)=\frac{n^2}{4}+\frac{3n}{2}-\frac12\log_2 n+c_{n\bmod 2}+O(n^{-1}).
\]
The source of this parity dependence is visible in \eqref{eq:F}. Since $(k+1)(n-k)=(n+1)^2/4-(k-(n-1)/2)^2$, the offsets of $k$ from the centre are integers for odd $n$ and half-integers for even $n$. We retain this distinction when computing the leading coefficients of the correction terms in Section~\ref{sec:expansion}.

\stephead{The error in the three-layer count}
Retaining the full binomial sum $F(n)$ reduces the relative error from polynomial to exponential order. Brightwell, Pr\"omel and Steger~\cite{bps} obtained this estimate in their study of the average number of linear extensions of a partial order. In the formulation of Brightwell and Luczak~\cite[Section~5]{bl}, there is a constant $C>1$ such that
\begin{equation}\label{eq:bps}
 P(n)=F(n)\bigl(1+O(C^{-n})\bigr).
\end{equation}
This estimate does not determine the sign of $P(n)-F(n)$. The difficulty is that $F(n)$ counts representations rather than posets. Some posets are counted more than once: both points of a two-element antichain can lie in the middle layer or both in the bottom layer. Other posets are omitted. In the disjoint union of two three-element chains, each chain would occupy all three layers, forcing the bottom point of one chain to lie below the top point of the other. Let $\mathcal K_n$ consist of the posets with at least one three-layer representation. Then
\begin{equation}\label{eq:AJ}
 P(n)-F(n)=\underbrace{P(n)-|\mathcal K_n|}_{A(n)}-\underbrace{\bigl(F(n)-|\mathcal K_n|\bigr)}_{J(n)}.
\end{equation}
Here $A(n)$ counts the omitted posets and $J(n)$ counts the excess representations after retaining one for each poset in $\mathcal K_n$. We prove that $J(n)\sim 2(n+1)F(n-1)$ and that $A(n)/J(n)$ grows exponentially in $n$.

\stephead{The fixed-order expansion}
To distinguish the different classes of omitted posets, place the bottom and top layers in one part of a bipartition and the middle layer together with a new isolated point in the other. A binary matrix between the two parts encodes the three-layer representation. Section~\ref{sec:patterns} extends this encoding to allow directed edges within the parts. Suppose that the internal edges form a star directed from its centre towards $j$ leaves. Each point in the opposite part admits just $2^j+1$ patterns on these $j+1$ positions: a zero at the centre forces zeros at every leaf, whereas a one leaves all leaf entries free. This gives the factor $p_j$ below. The third correction also includes two disjoint edges, which give the same exponential rate of decay as a three-leaf star.

Write $N=n+1$ and $(u)_m=u(u-1)\cdots(u-m+1)$, with $(u)_0=1$. Set
\[
 f_m(v)=\sum_{a=0}^m\binom ma v^a 2^{a(m-a)},\qquad
 p_j=\frac{2^j+1}{2^{j+1}}\quad(j\ge1).
\]
Thus $F(n)=f_n(2)$. For $n\ge3$, define
\begin{equation}\label{eq:D}
 \begin{aligned}
 D_1(n)&=(N)_2 f_{n-1}(3),\\
 D_2(n)&=(N)_3 f_{n-2}(5),\\
 D_3(n)&=(N)_4\left(\tfrac56 f_{n-3}(9)+3^{n-2}f_{n-3}(1)\right),\\
 D_j(n)&=2N\binom nj f_{n-j}(2^j+1)\qquad(4\le j\le n).
 \end{aligned}
\end{equation}
For $0\le r\le n$ put $M_r=F+\sum_{j=1}^rD_j$, so that $M_0=F$. We suppress the argument $n$ when convenient. The notation $\asymp_j$ means that the ratio of the two quantities lies between positive constants depending only on $j$.

\begin{theorem}[Expansion to every fixed order]\label{thm:main}
For $Z\in\{P,T\}$ and every fixed integer $r\ge0$, as $n\to\infty$,
\begin{equation}\label{eq:main}
 Z(n)-M_r(n)\sim D_{r+1}(n).
\end{equation}
For each fixed $j\ge1$, we have $D_j/F\asymp_j n^{j+1}p_j^{n/2}$.
\end{theorem}

Since $p_j$ decreases strictly, $D_{j+1}=o(D_j)$ for each fixed $j$. Applying the theorem at order $r+1$ gives
\[
 Z-M_r=D_{r+1}+O_r(D_{r+2}).
\]
In particular, $P-F\sim n(n+1)f_{n-1}(3)$. Hence \eqref{eq:bps} holds for every $1<C<2/\sqrt3$ but fails at $C=2/\sqrt3$. After the first two corrections the remainder is asymptotic to $D_3$. The complete binomial sums in \eqref{eq:D} are important because consecutive terms differ by an exponential factor. For example, $D_2=o(D_1/n)$, so a relative error bound of order $1/n$ for $D_1$ cannot resolve $D_2$.

\stephead{The change of sign}
For every fixed $r$, we have $M_r(n)<Z(n)$ for all sufficiently large $n$. As $j$ increases, however, $p_j$ tends to $1/2$ and the gap between successive exponential rates tends to zero. Theorem~\ref{thm:main} therefore gives no direct estimate for a truncation order growing with $n$. Since each $D_j(n)$ is positive, $M_r(n)$ increases strictly with $r$. To locate the sign change, we define the following index whenever the set on the right is nonempty:
\[
 r_Z(n)=\min\{0\le r\le n:M_r(n)\ge Z(n)\}.
\]
\begin{theorem}[Critical truncation order]\label{thm:cross}
Let $L=\log_2 N$. For $Z\in\{P,T\}$, the index $r_Z(n)$ exists for all sufficiently large $n$ and satisfies
\begin{equation}\label{eq:cross}
 r_Z(n)=\left\lceil L-\log_2 L-\tfrac32+o(1)\right\rceil .
\end{equation}
\end{theorem}
The $o(1)$ term in \eqref{eq:cross} is inside the ceiling. It can affect the integer obtained when $L-\log_2 L-3/2$ approaches an integer. By monotonicity, a partial sum minimising the absolute error must be either $M_{r_Z-1}$ or $M_{r_Z}$. Formula~\eqref{eq:cross} alone does not decide which is closer to $Z$.

Both proofs use a switch that moves the centre of a star from one part of the bipartition to the other. The switch preserves the poset but may change the number of leaves from $j$ to $\ell$. The pair of representations fixes the entries of a $j\times\ell$ rectangle in the matrix, accounting for a factor of $2^{-j\ell}$ in the count. If both indices exceed the truncation order, both representations are discarded. If neither exceeds it, both are retained. These two regions contribute to the remainder with opposite signs. Comparing the sums over them gives the critical order. Summing first over one index yields the untruncated formula of Theorem~\ref{thm:full}, with relative error $O(2^{-2n/3})$.

\stephead{Related enumeration problems}
Jenssen, Perkins and Potukuchi~\cite{jpp} studied random triangle-free graphs with $n$ vertices and $m$ edges. As $m$ decreases in the range $m=\Theta(n^{3/2}\sqrt{\log n})$, isolated edges and then larger trees appear within the parts of a maximum cut. They used the distribution of these internal edges to derive asymptotic counting formulae. Here too the starting point is a nearly bipartite structure. In a poset, however, the orientations of internal edges must respect transitivity, and moving the centre of a star requires changes to the matrix entries to preserve the underlying order.

For antichains in the Boolean lattice, Jenssen, Malekshahian and Park~\cite[Theorem~1.4]{jmp} combined containers with a cluster expansion to obtain an asymptotic expansion to every fixed order for the total number of antichains. We use containers only to find a nearly bipartite representation. We then count representations directly by their internal graphs and use the centre switch to correct for multiplicities. In this way the number of containers does not enter the estimates for the exponentially small correction terms.

Sections~\ref{sec:patterns} and~\ref{sec:structure} classify the internal graphs and bound the number of exceptional representations. Section~\ref{sec:switch} expresses the two contributions as sums over different regions of the same array and eliminates the truncation parameter. Sections~\ref{sec:expansion} and~\ref{sec:critical} prove Theorems~\ref{thm:main} and~\ref{thm:cross}, respectively. Section~\ref{sec:roots} applies the weighted formula to prescribed maximal elements and to incomparability in random posets.

%% file: patterns.tex
\sect{Three-layer representations and internal graphs}{Three-layer representations and internal graphs}\label{sec:patterns}
\subsection{Triangle sums and integer potentials}
Adjoin an isolated point $o$ to $Q\in\PP_n$ and put $V=[n]\cup\{o\}$. Encode the order by the skew-symmetric matrix $s$ with $s_{ij}=1$ if $i<_Qj$, $s_{ij}=-1$ if $j<_Qi$, and $s_{ij}=0$ otherwise. For a skew-symmetric integer matrix $r$ indexed by $V$, define the triangle sums
\[
 t_{ijk}(r)=r_{ij}+r_{jk}+r_{ki}.
\]
When the entries are in $\{0,\pm1\}$, transitivity is equivalent to $|t_{ijk}|\le1$ for every triple. Indeed, if $r_{ij}=r_{jk}=1$, the inequality forces $r_{ki}=-1$. Conversely, a triple violating the inequality can be ordered to exhibit a failure of transitivity.

\begin{lemma}\label{lem:anchor}
Consider all skew-symmetric integer matrices with $|t_{ijk}|\le1$, with no further restriction on individual entries. Their equivalence classes under the transformations
\begin{equation}\label{eq:potential}
 r'_{ij}=r_{ij}+h_i-h_j,\qquad h_i\in\mathbb Z
\end{equation}
are in bijection with $\PP_n$. Two matrices are equivalent if and only if all their triangle sums agree.
\end{lemma}
\begin{proof}
The transformation~\eqref{eq:potential} preserves triangle sums. Taking the integer potential $h_i=r_{oi}$ gives a matrix $s$ with $s_{ij}=t_{oij}(r)\in\{0,\pm1\}$ and with row and column $o$ identically zero. Deleting $o$ gives a poset on $[n]$. Conversely, adjoining $o$ as an isolated point to any such poset gives a representative of this form. Its entries are determined by the triangle sums, proving both assertions.
\end{proof}
This criterion is related to rotation equivalence of finite posets. Pach et al.~\cite[Theorem~3.14]{rotations} characterise rotation equivalence by restrictions to triples. Here the additional label $o$ selects a unique representative in which $o$ is isolated.

A \emph{representation} is a triple $(X,Y,r)$ with $X\sqcup Y=V$ and $r$ as in Lemma~\ref{lem:anchor}. Write $\pi$ for the map sending a representation to its poset. Interchanging the parts and applying the potential $h=\mathbf1_Y$ replaces an entry $u$ read from $X$ to $Y$ by $1-u$ in the new direction and leaves entries within each part unchanged. We identify the two resulting representations. We may therefore take $o\in Y$ or, alternatively, specify a point that must lie in $X$. A representation is \emph{standard} if all entries within each part vanish and all entries from $X$ to $Y$ belong to $\{0,1\}$.

Every standard representation satisfies the triangle-sum bound $|t_{ijk}|\le1$. Take $o\in Y$. The middle layer is $Y\setminus\{o\}$. For $i,i'\in X$ and $j\in Y\setminus\{o\}$, the representative in which $o$ is isolated satisfies
\[
 s_{ii'}=r_{i'o}-r_{io},\qquad s_{ij}=r_{ij}-r_{io}.
\]
Thus the points with $r_{io}=0$ form the bottom layer and those with $r_{io}=1$ form the top layer. Each remaining entry specifies one comparison between adjacent layers. This gives a bijection between standard and three-layer representations. Writing $x=|X|$ and $y=|Y|$, we obtain
\begin{equation}\label{eq:symm}
 F(n)=\sum_{x=0}^n\binom nx 2^{x(N-x)}=\tfrac12\sum_{x+y=N}\binom Nx 2^{xy}.
\end{equation}

\subsection{Stars and disjoint edges}
For the rest of this section the entries from $X$ to $Y$ are binary, while entries within a part may be $0,\pm1$. An entry $r_{uv}=1$ within a part defines an arc $u\to v$. The triangle sums impose a partial order on each part. For every arc $u\to v$ in $X$ we have $r_{uj}\ge r_{vj}$ for all $j\in Y$; for every arc $u\to v$ in $Y$ we have $r_{iu}\le r_{iv}$ for all $i\in X$. These are exactly the constraints from the remaining triples. Thus in the matrix on $X\times Y$, the ones in each column form a down-set of $X$ and the ones in each row form an up-set of $Y$.

The \emph{internal graph} $G$ is the disjoint union of the two comparability graphs with isolated vertices removed. It includes every comparable pair within either part. We call $V(G)$ the \emph{support} of the representation. Let $i(G)$ be the number of independent sets, including the empty set, and put $p(G)=i(G)/2^{|V(G)|}$. Thus $p(G)$ is the probability that a uniformly chosen vertex subset is independent. A down-set is determined by the antichain of its maximal elements, and the dual statement holds for up-sets. Consequently, for a component on $k$ vertices with $b$ independent sets, each point in the other part admits exactly $b$ of the $2^k$ possible patterns on that component.

To account for components in different parts, put
\begin{equation}\label{eq:B}
 B_k(a,b)=(N)_k\sum_{u+v=N-k}\binom{N-k}{u}a^u b^v2^{uv},\qquad B_k(a)=B_k(a,1).
\end{equation}
For $k>N$ we set $B_k(a,b)=0$; for $k\le N$ we have $B_k(a)=(N)_k f_{N-k}(a)$. Suppose the support has size $k$ and its induced orders in $X$ and $Y$ have $a$ and $b$ order ideals, respectively. If $u$ points outside the support lie in $Y$ and $v$ in $X$, then the entries with at least one endpoint outside the support can be filled in $a^ub^v2^{uv}$ ways. The count also depends on the block between the two parts of the support, the transitive orientations and the multiplicity of labellings.

If $G$ is a star, all arcs point towards its centre or all point away from it: any directed two-edge path would force its leaves to be adjacent. Write $S_j=K_{1,j}$, and let $P_j$ and $C_j$ denote the path and cycle on $j$ vertices, respectively. For $3\le s\le n$, let $\RR_s$ consist of the representations for which $G$ is empty, a star with at most $s$ leaves, or two disjoint edges. The edges may lie in the same part or in different parts.

\begin{figure}[htb]
\centering
\begin{tikzpicture}[x=1cm,y=1cm,pt/.style={circle,draw,fill=white,inner sep=0pt,minimum size=4.8pt},ed/.style={-{Stealth[length=1.8mm]},semithick},font=\small]
\node[pt] (v) at (0,0) {};
\foreach \k/\z in {1/.64,2/0,3/-.64}{\node[pt] (w\k) at (1.34,\z) {};\draw[ed] (v)--(w\k);}
\foreach \x in {4.57,9.16}{\foreach \y in {.48,-.48}{\node[pt] (a) at (\x,\y) {};\node[pt] (b) at (\x+1.34,\y) {};\draw[ed] (a)--(b);}}
\draw[dashed] (8.68,0)--(10.98,0);\node[right] at (10.8,.48) {$X$};\node[right] at (10.8,-.48) {$Y$};
\node at (.67,-1.15) {$\frac13 B_4(9)$};\node at (5.24,-1.15) {$\frac12 B_4(9)$};\node at (9.83,-1.15) {$3B_4(3,3)$};
\end{tikzpicture}
\caption{The three contributions to $D_3$. Only arcs within the parts are shown. The dashed line separates the two parts.}\label{fig:three}
\end{figure}
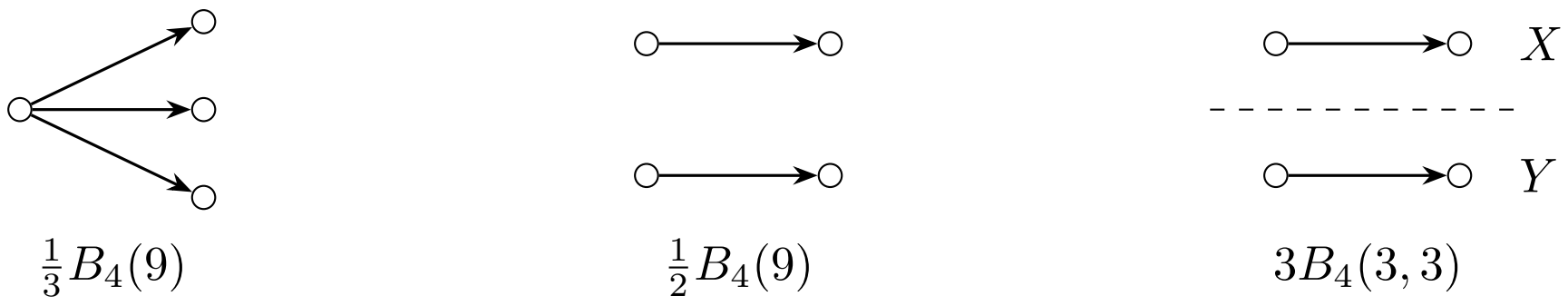

\begin{lemma}\label{lem:M}
For $3\le s\le n$, we have $|\RR_s|=M_s$.
\end{lemma}
\begin{proof}
Place the star in $X$. If its arcs point away from the centre, a zero at the centre of a column forces zeros at the leaves, whereas a one permits any pattern on the leaves. Reversing the arcs gives the same count, so there are $2^j+1$ choices per point of $Y$. For $j\ge2$ the centre is unique, there are two orientations, and the leaves are unordered. This gives $2B_{j+1}(2^j+1)/j!$. For a single edge, specifying its tail and head gives $B_2(3)$.

A three-leaf star contributes $B_4(9)/3$. Two disjoint edges in the same part can be interchanged and contribute $B_4(9)/2$. If the edges are in different parts, the two columns of the intervening block belong to the chain $00<10<11$, and the first column is at most the second. There are six such blocks. Dividing by two for interchange of the parts gives $3B_4(3,3)$. The sum of these three contributions is $D_3$; see Figure~\ref{fig:three}. The remaining terms agree with \eqref{eq:D}.
\end{proof}

\subsection{Independence probabilities and further corrections}
For $d\ge3$, let $A_d$ be obtained from $S_d$ by joining two leaves, and let $U_d$ be obtained by subdividing one edge of $S_d$ once. The following classification separates the graphs needed in the expansion from those absorbed by the error term.

\begin{lemma}\label{lem:list}
Apart from the empty graph, stars and two disjoint edges, the internal graphs satisfying $p(G)>25/64$ are precisely those in Table~\ref{tab:patterns}. The notation in the table is
\begin{equation}\label{eq:Ld}
 L_d=\frac{2}{d!}\bigl[B_{d+3}(3b_d)+c_d B_{d+3}(b_d,3)\bigr],\quad
 b_d=2^d+1,\quad c_d=3^d+2^d+1.
\end{equation}
\end{lemma}
\begin{table}[htb]
\centering\small
\caption{Representation counts grouped by independence probability.}\label{tab:patterns}
\renewcommand{\arraystretch}{1.38}
\begin{tabular}{@{}clll@{}}\toprule
$p(G)$ & Internal graph $G$ & Term & Number of representations \\ \midrule
$1/2$ & $K_3,\ P_4$ & $H$ & $B_3(4)+B_4(8)$ \\
$15/32$ & $S_2\sqcup K_2$ & $R_1$ & $L_2$ \\
$7/16$ & $U_3,\ C_4,\ A_3$ & $R_2$ & $B_5(14)+\tfrac94 B_4(7)$ \\
$27/64$ & $S_3\sqcup K_2,\ 3K_2$ & $R_3$ & $\tfrac12 B_6(27)+30B_6(9,3)$ \\
$13/32$ & $U_4,\ A_4,\ P_5$ & $R_4$ & $\tfrac13 B_6(26)+2B_5(13)$ \\
$51/128$ & $S_4\sqcup K_2$ & $R_5$ & $L_4$ \\ \bottomrule
\end{tabular}
\end{table}
\begin{proof}
Choose a vertex $v$ of maximum degree $d$. Separating independent sets according to whether they contain $v$ gives
\begin{equation}\label{eq:vertex}
 2p(G)=p(G-v)+2^{-d}p(G-N[v]),
\end{equation}
where $N[v]$ is the closed neighbourhood of $v$. Suppose first that $d\ge3$. If $G-v$ has at least two edges, then $p(G-v)\le5/8$ and hence $p(G)\le3/8$. If $G-v$ is edgeless, then $G$ is a star. If it has exactly one edge, the number of endpoints of that edge adjacent to $v$ is two, one or zero. The corresponding graphs are $A_d$, $U_d$ and $S_d\sqcup K_2$, respectively. The first two have probability $3/8+2^{-d-1}$ and the third has probability $3/8+3\cdot2^{-d-3}$. In each case the strict inequality holds precisely for $d\in\{3,4\}$.

If $d\le2$, every component is a path or a cycle. The endpoint recurrence gives $3,5,8,13,21$ independent sets for paths on two through six vertices; cycles on three through five vertices have $4,7,11$, respectively. A graph containing a six-vertex path has $p(G)\le21/64$. Since $p$ is multiplicative on disjoint unions, two components neither of which is a single edge give $p(G)\le(5/8)^2=25/64$. With two components, one a single edge, the other must be a single edge or a three-vertex path. Three components must all be single edges, and four or more give $p(G)\le(3/4)^4<25/64$. This completes the classification.

For a connected graph placed in $X$, the coefficient accounting for labels and orientations is the number of transitive orientations divided by the order of its automorphism group. A triangle gives a total order. The paths $P_4,P_5$ and the cycle $C_4$ admit only alternating orientations, with coefficients $1,1,1/4$, respectively. The tree $U_d$ has two alternating orientations and $d-1$ interchangeable short leaves, giving $2/(d-1)!$. In $A_d$ the centre must be first or last in the total order on the triangle. The other two vertices of the triangle may be interchanged, and the pendant edges have forced directions. This gives $4/[2(d-2)!]$. These counts yield $H,R_2,R_4$.

For $S_d\sqcup K_2$ in one part, each point in the other part admits $3b_d$ patterns. When the components lie in different parts, put the star in $X$. The block between the star and the edge is a nested pair of down-sets. Suppose the centre is minimal. There is one choice if the larger set is empty. If it consists of the centre and $k$ leaves, the smaller set has $1+2^k$ choices. Thus the number of blocks is
\[
 1+\sum_{k=0}^d\binom dk(1+2^k)=c_d.
\]
Duality gives the same count for the reverse orientation, so the total contribution is $L_d$. For three disjoint edges the coefficient is $1/3!$ if all lie in one part. Otherwise take two edges in $X$, giving $6^2/2!=18$. Adding the coefficients $1/3$ and $36/3$ from $L_3$ gives $R_3$. In particular, the contributions of $3K_2$ and $S_3\sqcup K_2$ to $R_3$ have the same order of magnitude.
\end{proof}

Let $\GG_s$ be the union of $\RR_s$ and the representations listed in Table~\ref{tab:patterns}. Then
\begin{equation}\label{eq:G}
 |\GG_s|=M_s+H+\sum_{i=1}^{5}R_i\qquad(3\le s\le n).
\end{equation}
The parameter $s$ limits the number of leaves only when the entire internal graph is a star. It does not restrict the graphs in the table.

%% file: structure.tex
\sect{Near-bipartite structure and exceptional pairs}{Near-bipartite structure and exceptional pairs}\label{sec:structure}
Section~\ref{sec:patterns} counts representations with a prescribed internal graph. We now ask the converse question: given a poset, how can we find a suitable bipartition and integer potential? Fix a linear extension and colour each edge of the complete graph according to whether its endpoints are comparable. On three points in increasing order, transitivity forbids precisely the colouring in which the first two and the last two points are comparable but the first and last are not.

The container theorem of Falgas-Ravry et al.~\cite[Theorem~2.6]{fosu,fou} covers all ordered colourings avoiding a prescribed family of patterns by a collection of templates. A template specifies the colours available on each edge. In the two-colour setting above, for any fixed $\eta>0$ one can use $2^{o(N^2)}$ templates, each permitting the forbidden pattern on at most a fraction $\eta$ of the triples. Terry~\cite[Theorem~6]{terry} obtained a corresponding covering theorem for classes defined by forbidden structures of bounded size in a finite relational language. Here, for each template with sufficiently many free pairs, we also need a bipartition and an integer potential that make almost all internal entries zero simultaneously for every assignment. We first give a quantitative container bound and then construct the common potential.

For an arbitrary representation $(X,Y,r)$ call a pair \emph{exceptional} if it lies within a part and $r_{ij}\ne0$, or if $i\in X$, $j\in Y$ and $r_{ij}\notin\{0,1\}$. The \emph{exception graph} on $V$ has the exceptional pairs as its edges. Write $\Delta$ for its maximum degree and put $\delta=N^{-1/40}$. Call a representation \emph{sparse} if
\[
 |x-N/2|\le\delta N,\qquad \Delta\le 15\delta N.
\]
Since $\delta\to0$, there are at most $2^{o(N)}$ possibilities for the exceptional neighbourhoods of any fixed number of vertices in a sparse representation.

\begin{lemma}\label{lem:structure}
All but at most $2^{N^2/4-\Omega(N^{19/10})}$ posets in $\PP_n$ admit a sparse representation.
\end{lemma}
\begin{proof}
Put $L_0=N^{19/10}$. First we choose a bipartition and an integer potential common to all assignments in a given container, confining the exceptional pairs to $O(L_0)$ positions. We then adjust the vertices of large exceptional degree separately for each assignment.

\stephead{Forbidden triples and containers}
Let $s$ be the comparison matrix after adjoining the isolated point $o$. Successively removing minimal elements gives a linear extension $\prec$. Fix this extension. For $i\prec j$ the entry $s_{ij}$ lies in $\{0,1\}$, and skew-symmetry determines the reverse entry. For $i\prec j\prec k$ the condition $|s_{ij}+s_{jk}-s_{ik}|\le1$ excludes exactly the pattern $(1,1,0)$ on $(ij,jk,ik)$. Form the $3$-uniform hypergraph $\mathcal H$ with vertices $(ij,b)$ for $i\prec j$ and $b\in\{0,1\}$ and edges $\{(ij,1),(jk,1),(ik,0)\}$ for $i\prec j\prec k$. It has fewer than $N^2$ vertices and maximum degree at most $N$. Two distinct vertices lie in at most one edge, since two distinct pairs occurring together determine the three labels. A valid assignment selects an independent set $J$. For an upper bound we may drop the requirement that row $o$ vanish.

Balogh, Morris and Samotij~\cite{balogh-morris-samotij} and Saxton and Thomason~\cite{saxton-thomason} independently proved container theorems for independent sets in hypergraphs. For a survey of the method, see~\cite{bms-survey}. We give a direct proof of the bound needed here, using the fact that two vertices of $\mathcal H$ lie together in at most one edge.

Initially let $U$ be the entire vertex set, let $\Gamma$ be the empty graph on $U$, and put $W=\varnothing$. Break ties according to a fixed ordering and remove incident edges whenever a vertex is deleted. Repeat the following steps.
\begin{enumerate}
\setlength{\itemsep}{3pt}\setlength{\parskip}{0pt}
\item If $\Gamma$ has maximum degree at least $\sqrt N$, choose a vertex $v$ of maximum degree. If $v\in J$, add $v$ to $W$ and delete all its neighbours in $\Gamma$ from $U$. In either case delete $v$ and return to step~1.
\item Otherwise, if $\mathcal H[U]$ has maximum degree at least $N^{3/4}$, choose a vertex $v$ of maximum degree in this hypergraph. If $v\in J$, add it to $W$ and join the other two vertices of each current hyperedge containing $v$ by an edge of $\Gamma$. In either case delete $v$ and return to step~1. Stop if neither step applies.
\end{enumerate}
Each auxiliary edge forms a hyperedge with a recorded vertex. Thus $J\cap U$ remains independent in $\Gamma$, and none of the neighbours removed in step~1 belongs to $J$. At termination, $J\subseteq C:=U\cup W$.

The edges added at any execution of step~2 form a matching, and none has been added earlier: either failure would place a pair of vertices in two hyperedges. Just before an addition the maximum degree of $\Gamma$ is less than $\sqrt N$, so it never exceeds $\lceil\sqrt N\rceil$. Extend the deletion order arbitrarily to the remaining vertices. Charge each auxiliary edge to its earlier endpoint in this order. Each vertex receives at most $\lceil\sqrt N\rceil$ charges, giving $O(N^{5/2})$ edge additions in total. Recording a vertex in step~1 removes at least $\sqrt N$ neighbours, while recording one in step~2 adds at least $N^{3/4}$ edges. The two steps therefore record $O(N^{3/2})$ and $O(N^{7/4})$ vertices, respectively.

Each chosen maximum-degree vertex belongs to $J$ if and only if it belongs to $W$. Hence $W$ determines the entire procedure and the container $C$. Choosing $O(N^{7/4})$ vertices from fewer than $N^2$ gives at most $2^{O(N^{7/4}\log N)}$ containers. At termination $U$ spans at most $N^2N^{3/4}$ hyperedges, and at most $N|W|$ hyperedges meet $W$. Thus $\mathcal H[C]$ has $O(N^{11/4})$ edges.

\stephead{A bipartition from the free pairs}
Discard any container that has no available value for some pair. Call a pair \emph{free} if both values are available. Let $G_{\rm f}$ be the graph of free pairs on $V$ and let $f$ be its number of edges. A container admits at most $2^f$ assignments. Summing over the choices of linear extension, we can bound the number of posets arising from containers with $f<N^2/4-L_0$ by
\[
 N!\,2^{O(N^{7/4}\log N)}2^{N^2/4-L_0}=2^{N^2/4-\Omega(L_0)}.
\]
Fix one of the remaining containers. All constants below are uniform in the container and the linear extension.

Every triangle of $G_{\rm f}$ gives a distinct hyperedge in the container, so there are $O(N^{11/4})$ triangles. Remove the vertices lying in more than $N^{15/8}$ triangles. Counting incidences shows that this removes $O(N^{7/8})$ vertices and $O(N^{15/8})=o(L_0)$ edges. Let $m$ be the number of remaining edges. Choose a vertex of maximum degree, let $X$ be its neighbourhood and let $Y$ consist of the other vertices, including the chosen vertex. Write $e(X),e(Y)$ for the internal edge counts and $e(X,Y)$ for the number of edges between the parts. Counting triangles through the chosen vertex and summing degrees over $Y$ give
\[
 e(X)\le N^{15/8},\qquad e(X,Y)+2e(Y)\le |X||Y|.
\]
Consequently,
\[
 N^2/4-O(L_0)\le m-e(X)=e(X,Y)+e(Y)\le |X||Y|-e(Y)\le N^2/4.
\]
It follows that $e(Y)=O(L_0)$ and $e(X,Y)\ge N^2/4-O(L_0)$. Restore the removed vertices to the two parts by a fixed rule. This cannot decrease the number of edges between the parts. Since $xy=N^2/4-(x-N/2)^2$, we obtain
\[
 x,y=N/2+O(\sqrt{L_0}),\qquad xy-e(X,Y)=O(L_0),\qquad f\le N^2/4+O(L_0),
\]
where the last bound also uses the fact that the restored vertices are incident with only $O(N^{15/8})$ edges.

\stephead{A common potential for the container}
Read entries from $X$ to $Y$. For a free pair $ij$, the possible values of $s_{ij}$ are $\{\ell_{ij},\ell_{ij}+1\}$, where $\ell_{ij}=0$ if $i\prec j$ and $\ell_{ij}=-1$ if $j\prec i$. Put $\ell_{ij}=0$ provisionally on nonfree pairs between the parts. Among triples meeting both parts, call a triple regular if its two pairs between the parts are free and the container does not contain the entire forbidden pattern on the triple. There are at most $O(NL_0)+O(N^{11/4})=O(NL_0)$ other triples, the first term accounting for nonfree pairs.

On a regular triple every choice of available values satisfies the triangle-sum bound. For $i,i'\in X$ and $j\in Y$, take the two extreme choices for $s_{i'j}-s_{ij}$ in $|s_{ii'}+s_{i'j}-s_{ij}|\le1$. The resulting upper and lower bounds for $s_{ii'}$ coincide. For $i\in X$ and $j,j'\in Y$ apply the same argument to $|s_{ij}+s_{jj'}-s_{ij'}|\le1$. This gives, respectively,
\[
 s_{ii'}=\ell_{ij}-\ell_{i'j},\qquad s_{jj'}=\ell_{ij'}-\ell_{ij}.
\]
When the first identity holds for both $j$ and $j'$, subtraction yields
\[
 \ell_{ij}-\ell_{i'j}-\ell_{ij'}+\ell_{i'j'}=0.
\]
Each irregular triple occurs in only $O(N)$ rectangles, so this identity holds for all but $O(N^2L_0)$ rectangles.

Choose $(i_0,j_0)$ uniformly in $X\times Y$. In the two identities for internal entries set $j=j_0$ and $i=i_0$, respectively, and in the rectangle identity set $i'=i_0$, $j'=j_0$. The expected total number of excluded pairs in these three applications is at most
\[
 O(NL_0)/y+O(NL_0)/x+O(N^2L_0)/(xy)=O(L_0).
\]
Fix a choice excluding only $O(L_0)$ pairs. Rectangles with repeated rows or columns satisfy the identity automatically. Let $E$ consist of the excluded pairs together with all nonfree pairs between the parts. Then $|E|=O(L_0)$. Set
\[
 h_i=-\ell_{ij_0}\quad(i\in X),\qquad
 h_j=\ell_{i_0j}-\ell_{i_0j_0}\quad(j\in Y),\qquad r_{uv}=s_{uv}+h_u-h_v.
\]
Outside $E$, the two identities on regular triples make the internal entries zero, and the rectangle identity moves the lower endpoint of each available range between the parts to zero. These ranges are therefore $\{0,1\}$. Both $E$ and $h$ depend only on the container and the ordering, not on the assignment.

\stephead{Controlling exceptional degrees}
Require that for every $A\subseteq X$ and $B\subseteq Y$ with $|A|,|B|\ge\delta N$, the entries of $r$ on $(A\times B)\setminus E$ include both zero and one. If a specified value is absent from a rectangle, at least $\delta^2N^2-O(L_0)$ free entries are fixed. We count among all $2^f$ fillings, without assuming independence under the validity constraints. There are at most $2^N$ rectangles and $L_0=o(\delta^2N^2)$. Thus the total number of assignments failing the condition is at most
\[
 N!\,2^{O(N^{7/4}\log N)}2^{N+1}2^{N^2/4-\delta^2N^2+O(L_0)}
 =2^{N^2/4-\Omega(N^{39/20})}.
\]

Fix a valid assignment satisfying the condition. Remove the set $Z$ of points of degree greater than $\delta N$ in $E$, leaving parts $X_0,Y_0$. Since $|Z|\le2|E|/(\delta N)=O(N^{37/40})=o(\delta N)$, both parts still have size $N/2+o(N)$ and the rectangle condition remains available. For $v\in Z$, consider $r_{vi}$ for $i\in X_0$ and $r_{vj}$ for $j\in Y_0$. As $|h_u|\le1$, these integers lie in $[-3,3]$. Call a value frequent on a side if it occurs there at least $\delta N$ times. Write $A_v,B_v$ for the respective sets of frequent values. Both are nonempty since each side has at most seven distinct values.

For any $a\in A_v$ and $b\in B_v$, the rectangle formed by the corresponding points contains both values of $r_{ij}$. From $|t_{vij}(r)|=|a+r_{ij}-b|\le1$ we obtain
\[
 |a-b|\le1,\qquad |a+1-b|\le1,\qquad b-a\in\{0,1\}.
\]
Thus $\max B_v-\min A_v\le1$ and $\min B_v\ge\max A_v$. The sum of the diameters is at most one, so at least one set is a singleton. If $A_v=\{a\}$, put $v$ in $X$ and add $-a$ to its potential. Its frequent entries towards $X_0$ become zero and those towards $Y_0$ lie in $\{0,1\}$. Otherwise $B_v=\{b\}$; put $v$ in $Y$ and add $-b$ to its potential. Its frequent entries towards $Y_0$ become zero and those towards $X_0$ lie in $\{-1,0\}$, as required after reversing direction.

These adjustments can be made simultaneously since the potential on $X_0\cup Y_0$ is unchanged. Each restored point has at most $14\delta N$ exceptional neighbours in $X_0\cup Y_0$, all arising from infrequent values. Within this set the remaining points have exceptional degree at most $\delta N$. Including the pairs meeting $Z$ gives
\[
 \Delta\le14\delta N+|Z|\le15\delta N,\qquad
 |x-N/2|\le O(\sqrt{L_0})+|Z|\le\delta N.
\]
If $o\in X$, interchange the parts and add one to the potential on the old $Y$. This replaces each entry $u$ between the parts by $1-u$ in the new direction and preserves the exception graph. By Lemma~\ref{lem:anchor} the poset is unchanged. The assignments discarded at the two stages account for at most $2^{N^2/4-\Omega(L_0)}$ posets in total.
\end{proof}

Lemma~\ref{lem:structure} reduces the problem to counting sparse representations. To bound the contribution from those outside $\GG_n$, write
\begin{equation}\label{eq:error}
 \epsn=F(n)2^{-2n/3}.
\end{equation}
\begin{lemma}\label{lem:discard}
There are $O(\epsn)$ sparse representations outside $\GG_n$.
\end{lemma}
\begin{proof}
Fix a bipartition with $o\in Y$ and use $2^{xy}$ as the reference count. For any two vertices, either part contains $N/2-o(N)$ third vertices that form no exceptional pair with either of them. For an exceptional pair within a part, choosing such a third vertex in the same part shows that the exceptional entry must be $\pm1$. For an exceptional pair $ij$ with $i\in X$ and $j\in Y$, choose such a $z\in X$. Then $|r_{ij}-r_{zj}|\le1$, so $r_{ij}$ is $-1$ or $2$, forcing $r_{zj}$ to be zero or one, respectively. A choice in $Y$ gives the analogous row constraint.

Let $\nu$ be the matching number of the exception graph. The endpoints of a maximum matching cover all exceptional edges. Record these endpoints, their exceptional neighbourhoods and the corresponding entries. For fixed $\nu$, the entropy bound for binomial sums bounds the number of records by
\begin{equation}\label{eq:record}
 N^{2\nu}\left(\sum_{j\le15\delta N}\binom Nj 2^j\right)^{2\nu}
 =2^{o(\nu N)}\qquad(\nu\ge1).
\end{equation}
The estimate is uniform in $\nu$ because $\delta\log(1/\delta)=o(1)$.

\stephead{Matching number at least four}
Select $t=\min(\nu,\lfloor N/100\rfloor)$ matching edges. For each internal edge take third vertices in the opposite part, and for each edge between the parts take them in $X$. Exclude the $2t$ selected endpoints and the exceptional neighbours of the two endpoints of the edge under consideration. This gives at least $(1/2-31\delta)N-2t$ tests per edge. An internal edge allows at most three of four possible pairs of bits; an edge between the parts forces one bit. Each tested entry has just one endpoint among the $2t$ selected vertices, so the tests use disjoint sets of entries. Including the records, the ratio to the reference count is at most
\[
 2^{o(\nu N)}(3/4)^{t((1/2-31\delta)N-2t)}.
\]
If $t=\nu$, this is at most $2^{-0.19\nu N}$ for large $N$, since $0.48\log_2(4/3)>0.19$. Otherwise it is $2^{-\Omega(N^2)}$. Summing over $\nu\ge4$ gives $o(2^{-2n/3})$.

\stephead{Matching number at most three}
If an exceptional pair joins the two parts, using third vertices on both sides fixes $N-o(N)$ distinct entries in one row and one column together. Even after counting records the ratio is at most $2^{-N+o(N)}$. Suppose now that all exceptional edges are internal. If $\nu=0$ the representation is standard. Otherwise every nonisolated vertex is one of at most six matching endpoints or an exceptional neighbour of one. Writing $U\subseteq X$ and $W\subseteq Y$ for the two parts of the support, we have
\[
 |U|+|W|\le 6(1+15\delta N)=o(N).
\]
Thus each part has $N/2-o(N)$ vertices outside the support, even if the number of internal edges grows with $N$. Let $p_X,p_Y$ be the independence probabilities of the two comparability graphs. Imposing only the constraints on the disjoint rectangles $U\times(Y\setminus W)$ and $(X\setminus U)\times W$ gives a ratio of at most
\[
 p_X^{y-|W|}p_Y^{x-|U|}\le(p_Xp_Y)^{N/2-o(N)}.
\]
Outside $\GG_n$, Lemma~\ref{lem:list} gives $p_Xp_Y=p(G)\le25/64$. Multiplying by \eqref{eq:record} yields an upper bound of
\[
 2^{-N\log_2(8/5)+o(N)}=o(2^{-2n/3}),
\]
since $(8/5)^3>4$. Summing over the bipartitions by \eqref{eq:symm} proves the lemma.
\end{proof}

%% file: switch.tex
\sect{Centre switches and weighted enumeration}{Centre switches and weighted enumeration}\label{sec:switch}
\subsection{Moving the centre of a star}
\begin{figure}[htb]
\centering
\begin{tikzpicture}[font=\small,pt/.style={circle,draw,fill=white,minimum size=5pt,inner sep=0pt},ed/.style={semithick,-{Stealth[length=1.8mm]}}]
\foreach \d/\h in {0/0,7.25/1}{\begin{scope}[shift={(\d,0)}]
\foreach \y/\k in {.77/1,0/2,-.77/3}{\node[pt,label=left:$a_\k$] (a\k) at (0,\y) {};}
\foreach \y/\k in {.50/1,-.50/2}{\node[pt,label=right:$b_\k$] (b\k) at (4.1,\y) {};}
\ifnum\h=0
\draw[dashed] (2.5,-1.08)--(2.5,1.08);\node[pt,label=above:$v$] (v) at (1.55,0) {};
\foreach \k in {1,2,3}{\draw[ed] (v)--(a\k);}
\else
\draw[dashed] (1.6,-1.08)--(1.6,1.08);\node[pt,label=above:$v$] (v) at (2.55,0) {};
\foreach \k in {1,2}{\draw[ed] (b\k)--(v);}
\fi
\end{scope}}
\draw[ed] (4.98,0)--node[above] {$h_v=-1$} (6.37,0);
\end{tikzpicture}
\caption{Moving the centre of a three-leaf star produces a two-leaf star. The six entries in $J\times I$ are zero in both representations.}\label{fig:move}
\end{figure}
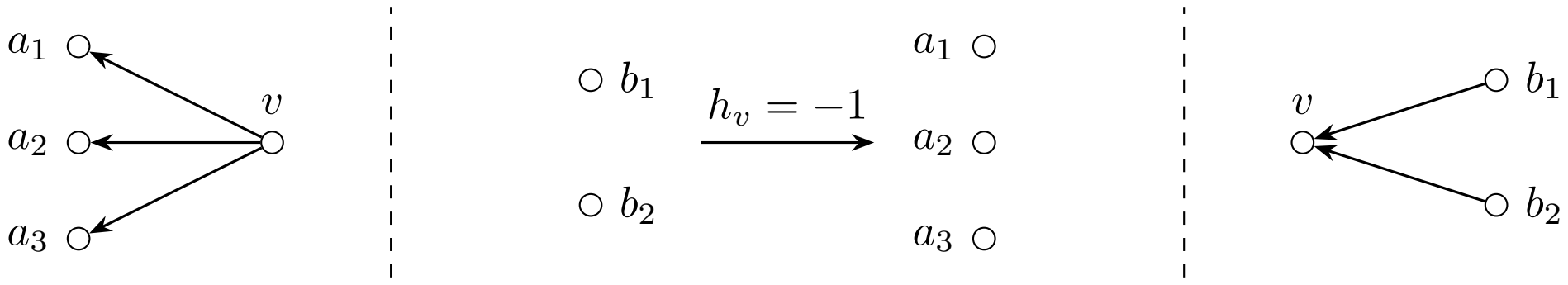

Write $V=\{v\}\sqcup A\sqcup B$. Take $X=A\cup\{v\}$ and $Y=B$. Suppose that the internal arcs are precisely $v\to a$ for $a\in J\subseteq A$ and that the entries between the parts are binary. Put $I=\{b\in B:r_{vb}=0\}$, $j=|J|$ and $\ell=|I|$. The triangle-sum condition is equivalent to requiring that every entry on $J\times I$ be zero. Move $v$ to the part containing $B$ and set $h_v=-1$, with all other potentials zero. Then
\[
 r'_{av}=1-r_{va},\qquad r'_{vb}=r_{vb}-1.
\]
The new internal arcs are precisely $b\to v$ for $b\in I$. By Lemma~\ref{lem:anchor} the two representations encode the same poset. If the original arcs all point towards the centre, take $I=\{b\in B:r_{vb}=1\}$ instead. The entries on $J\times I$ are then all one, and the move uses the zero potential. We call either operation a \emph{centre switch}, allowing $I$ or $J$ to be empty. Figure~\ref{fig:move} illustrates the first case.

Call two representations adjacent if one is obtained from the other by a centre switch. At the start of a switch, name the part containing $v$ first. Orient the pair in the direction that uses $h_v=-1$. This orientation is unique. Indeed, reversing a switch requires interchanging the parts at each endpoint. At the original source and target, these interchanges add the potentials $\mathbf1_B$ and $\mathbf1_{B\cup\{v\}}$, respectively. The reverse potential at $v$ is therefore $-1-h_v$. Since $N\ge3$, the two unordered bipartitions determine the unique point that moves. This argument also covers $j=0$ or $\ell=0$.

Let $\varphi:\PP_n\to[-1,1]$. Give a representation $R$ weight $\varphi(\pi(R))$ and give an adjacent pair the common weight of its endpoints. Write $\GG_s(\varphi)$ for the total weight of the representations in $\GG_s$, and $W_{j,\ell}(\varphi)$ for the total weight of the oriented pairs with $j$ leaves at the source and $\ell$ at the target. We omit $\varphi$ when it is identically one. Once $v,A,J,I$ are fixed, exactly $|A||B|-j\ell$ entries are free. Hence
\begin{equation}\label{eq:W}
 W_{j,\ell}=N\sum_{a+b=n}\binom na\binom aj\binom b\ell 2^{ab-j\ell}.
\end{equation}
Here $a=|A|$, $b=|B|$, and the sum is restricted to $a\ge j$, $b\ge\ell$. Put
\[
 W_s^-(\varphi)=\sum_{0\le j,\ell\le s}W_{j,\ell}(\varphi),\qquad
 W_s^+(\varphi)=\sum_{s<j,\ell\le n}W_{j,\ell}(\varphi).
\]

\begin{proposition}[Weighted switching formula]\label{prop:switch}
Uniformly over all integers $3\le s\le n$ and all functions $\varphi:\PP_n\to[-1,1]$,
\begin{equation}\label{eq:weighted}
 \sum_{Q\in\PP_n}\varphi(Q)=\GG_s(\varphi)+W_s^+(\varphi)-W_s^-(\varphi)+O(\epsn).
\end{equation}
In particular,
\begin{equation}\label{eq:residual}
 P-M_s=H+\sum_{i=1}^5 R_i+W_s^+-W_s^-+O(\epsn).
\end{equation}
\end{proposition}
\begin{proof}
Put $t=\lceil\sqrt N\rceil$. Form a graph on $\GG_t$ by joining adjacent representations. Uniqueness of the orientation gives $W_t^-$ edges, and the maximum degree is at most $2N$. Both ends of every edge belong to the same fibre of $\pi$. We first bound the number of empty fibres and then describe the subgraphs induced by the nonempty fibres.

\stephead{Empty fibres}
By Lemmas~\ref{lem:structure} and~\ref{lem:discard} and the central term in \eqref{eq:symm}, all but $O(\epsn)$ posets outside $\pi(\GG_t)$ have a star representation with more than $t$ leaves. The switched star must also have more than $t$ leaves, since otherwise the poset would belong to $\pi(\GG_t)$. There are at most $W_t^+$ such posets. For $j,\ell>t$ we have
\[
 \binom aj\binom b\ell 2^{-j\ell}\le 2^{-j\ell(1-2\log_2 N/(t+1))}
 \le 2^{-N+O(\sqrt N\log N)}.
\]
Since $\sum_{a+b=n}\binom na2^{ab}=2F(n-1)\le2F(n)$, this gives $W_t^+=o(\epsn)$.

\stephead{Exceptional representations}
For sufficiently large $n$, every representation in $\GG_t$ has at most $t$ internal edges. Call a row or column of the matrix on $X\times Y$ nearly constant if it contains at most $3t+5$ zeros or at most $3t+5$ ones. Consider the following conditions.
\begin{enumerate}
\setlength{\itemsep}{2pt}\setlength{\parskip}{0pt}
\item[(i)] $\min(x,y)\ge0.49N$. Every subrectangle with one side of length at least $N/5$ and the other of length at least $2t+4$ contains at least $t+1$ zeros and at least $t+1$ ones.
\item[(ii)] At most one row or column is nearly constant. If one exists, its index is incident with every internal edge.
\end{enumerate}
Call a representation exceptional if it fails either condition, and let $\beta_n$ count these representations. For a fixed bipartition, the internal entries can be chosen in at most $N^{O(t)}=2^{o(N)}$ ways. If $\min(x,y)<0.49N$, then $xy\le N^2/4-10^{-4}N^2$. For the remaining bipartitions the proportion of all $2^{xy}$ fillings violating the rectangle condition is at most
\[
 2^{N+1-(N/5)(2t+4)}\sum_{i=0}^t\binom{N^2}{i}=2^{-\Omega(N^{3/2})}.
\]
The proportion for which a specified row or column of length $m$ is nearly constant is $2^{-m+O(t\log N)}$. Two distinct rows or columns have at most one entry in common, so the proportion with at least two nearly constant rows or columns is at most $2^{-0.98N+o(N)}$. If an internal edge misses the index of a nearly constant row or column, it still imposes constraints on at least $0.49N-1$ disjoint pairs of entries outside that row or column. The proportion for this case is at most
\[
 2^{-0.49N+o(N)}(3/4)^{0.49N-1}.
\]
Since $0.49(1+\log_2(4/3))>0.69$, counting the choices and summing over the bipartitions by \eqref{eq:symm} yields $\beta_n=O(F2^{-0.68n})$. In particular, $N\beta_n=o(\epsn)$.

\stephead{Structure of a nonempty fibre}
Let $(X,Y,r)$ satisfy (i) and (ii), and suppose $(X',Y',r')\in\GG_t$ represents the same poset. By Lemma~\ref{lem:anchor}, the matrices differ by an integer potential. This potential is constant on any intersection of an old part with a new part that contains at least $2t+4$ points. Indeed, the pairs on which both internal entries vanish form a complete graph with at most $2t$ edges removed, which is still connected.

Each old part meets some new part in at least $0.49N/2>N/5$ points. These two large intersections must lie in different new parts. Otherwise all but at most $t$ entries between them would vanish in the new matrix. The corresponding rectangle of the old matrix would then be constant except in those positions, contrary to (i). Interchange the new parts and complement the entries between them if necessary, so that the two large intersections are $A=X\cap X'$ and $B=Y\cap Y'$. Comparing each remaining intersection with the large intersection in the same new part gives, by the same argument,
\[
 |X\cap Y'|<2t+4,\qquad |Y\cap X'|<2t+4.
\]
The old matrix on $A\times B$ contains both values, and the new entries are still binary. The potentials on the two large intersections must therefore agree. We may normalise both to zero.

Each point that changes parts indexes a row or column in the original matrix. On the large intersection in the opposite part, this row or column is constant apart from at most $t$ entries. Fewer than $2t+4$ other entries remain, so it is nearly constant. By (ii) at most one point moves. If none moves the representations coincide. Otherwise, by interchanging the parts in both representations if necessary, suppose that $v$ moves from $X$ to $Y'$. Every original internal edge is incident with $v$. Choose $a\in A$ not joined to $v$ by an internal edge. The new entry $r'_{av}$ is binary, so $h_v\in\{-1,0\}$. At most $t$ of the new internal entries $r_{vb}+h_v$ for $b\in B$ are nonzero. Hence the majority value in the old row determines $h_v$ uniquely.

If $h_v=-1$, then $r'_{av}=1-r_{va}\in\{0,1\}$ for all $a\in A$, so all original arcs point away from $v$. If $h_v=0$, then $r'_{av}=-r_{va}\in\{0,1\}$, so they all point towards $v$. These are exactly the two centre switches. Thus any second representation in the fibre is unique and adjacent to the first.

Every fibre containing a nonexceptional representation therefore induces either a single vertex or two vertices joined by one edge. In each case the number of vertices minus the number of edges is one. The other nonempty fibres together contain at most $\beta_n$ vertices and $N\beta_n$ edges. Within each fibre all vertices and edges have the same weight, of absolute value at most one. The bound on empty fibres and $N\beta_n=o(\epsn)$ now give \eqref{eq:weighted} for $s=t$.

\stephead{Eliminating the auxiliary cutoff}
If the entire internal graph is a star with at least four leaves, its centre and switch are unique. When the cutoff increases from $s$ to $s+1$ for $3\le s<n$, the total weight added is the sum of row $s+1$ and column $s+1$ of $(W_{j,\ell}(\varphi))$, with the diagonal entry counted twice. On the other hand,
\[
 W_s^+(\varphi)-W_s^-(\varphi)=\sum_{j,\ell=0}^n
 \bigl(1-\mathbf 1_{j\le s}-\mathbf 1_{\ell\le s}\bigr)W_{j,\ell}(\varphi).
\]
It follows that $\GG_s(\varphi)+W_s^+(\varphi)-W_s^-(\varphi)$ is independent of $s$. No symmetry of the weighted array is required. Setting $\varphi\equiv1$ and using \eqref{eq:G} gives \eqref{eq:residual}.
\end{proof}

\subsection{A formula without a truncation parameter}
In the unweighted case $W_{j,\ell}=W_{\ell,j}$. Summing over $\ell$ in \eqref{eq:W} introduces the factor $(1+2^{-j})^b$. Since $\binom na\binom aj=\binom nj\binom{n-j}b$, the row sums are
\begin{equation}\label{eq:omega}
 \omega_j=\sum_{\ell=0}^n W_{j,\ell}=N\binom nj f_{n-j}(2^j+1).
\end{equation}
Write $Q=\tfrac12 B_4(9)+3B_4(3,3)$ for the contribution of two disjoint edges. Then $\omega_0=NF$, $\omega_1=D_1$, $2\omega_2=D_2$, $2\omega_3=D_3-Q$ and $2\omega_j=D_j$ for $j\ge4$.

\begin{theorem}[Untruncated formula]\label{thm:full}
Define
\begin{equation}\label{eq:hat}
 \widehat P(n)=-nF(n)+N\sum_{j=2}^n\binom nj f_{n-j}(2^j+1)+Q+H.
\end{equation}
With $R_1,\ldots,R_5$ as in Table~\ref{tab:patterns}, we have
\begin{equation}\label{eq:full}
 P(n)=\widehat P(n)+\sum_{i=1}^5R_i(n)+O\!\left(F(n)2^{-2n/3}\right).
\end{equation}
\end{theorem}
\begin{proof}
At $s=n$ we have $W_n^+=0$ and $W_n^-=\sum_{j=0}^n\omega_j$. Substitution in \eqref{eq:residual} gives $F-\omega_0=-nF$ for standard representations and $D_1-\omega_1=0$ for single edges. For $j\ge2$ the star contribution falls from $2\omega_j$ to $\omega_j$, while $Q$ is unchanged. Equation~\eqref{eq:omega} gives the result.
\end{proof}

Restrict the switching graph to standard representations. A fibre containing a nonexceptional standard representation still induces a single vertex or an edge. Both ends of an edge are standard exactly when $j=\ell=0$. Hence the excess count in \eqref{eq:AJ} is
\begin{equation}\label{eq:J}
 J(n)=W_{0,0}+O(N\beta_n)=2NF(n-1)+O(\epsn).
\end{equation}

%% file: expansion.tex
\sect{The fixed-order expansion and its coefficients}{The fixed-order expansion and its coefficients}\label{sec:expansion}
\subsection{Estimates near the centre}
Let $\Lambda_n=\mathbb Z+N/2$ and write
\[
 C_n(t)=\sum_{u\in\Lambda_n}2^{-u^2}t^u,\qquad C_n=C_n(1),\qquad
 V_n=C_n^{-1}\sum_{u\in\Lambda_n}u^2 2^{-u^2}.
\]
For fixed $t>0$ these quantities depend on $n$ only through its parity. By \eqref{eq:symm}, the weights $\binom Nx2^{xy}/(2F)$, with $0\le x\le N$ and $y=N-x$, define a probability distribution. Write $\EE_0$ for expectation with respect to this distribution.

\begin{lemma}\label{lem:gauss}
As $n\to\infty$,
\begin{equation}\label{eq:gauss}
 F(n)=C_n\sqrt{\frac{2}{\pi N}}\,2^{N^2/4+N-1}
 \left(1-\frac{1/4+2V_n}{N}+O(N^{-2})\right).
\end{equation}
For fixed $t>0$ and a fixed nonzero polynomial $g$ with leading term $hx^k$,
\begin{equation}\label{eq:g}
 \EE_0[g(x)t^y]=h(N/2)^k t^{N/2}\frac{C_n(t)}{C_n}\bigl(1+O(N^{-1})\bigr).
\end{equation}
For fixed $k$ and fixed $a,b>0$,
\begin{equation}\label{eq:scale}
 B_k(a,b)/F(n)\asymp_{k,a,b} n^k(ab/2^k)^{n/2}.
\end{equation}
\end{lemma}
\begin{proof}
Write $y=N/2+u$, so that $xy=N^2/4-u^2$. Stirling's formula gives, uniformly for $|u|\le N^{1/10}$,
\[
 \binom N{N/2+u}=2^N\sqrt{\frac2{\pi N}}
 \left(1-\frac{1/4+2u^2}{N}+O\left(\frac{1+u^4}{N^2}\right)\right).
\]
The remaining binomial coefficients are bounded by the central coefficient. Even after multiplication by any fixed power of $|u|$, the sum of $2^{-u^2}t^u$ outside this interval decays faster than every fixed negative power of $N$. Summation gives \eqref{eq:gauss}. Using $g(N/2-u)=h(N/2)^k(1+O((1+|u|)/N))$ in the central interval gives \eqref{eq:g}. Finally, put $m=N-k$. The sum in \eqref{eq:B} has order
\[
 m^{-1/2}2^{m^2/4+m}(ab)^{m/2},
\]
since the remaining lattice weights are $2^{-u^2}(a/b)^u$. Multiplication by $(N)_k$ and division by \eqref{eq:gauss} give \eqref{eq:scale}.
\end{proof}

In particular, $F(n-1)/F(n)\asymp2^{-N/2}$. For fixed $j$, every summand in the expression for $D_j$ as a linear combination of the $B_k(a,b)$ has $k=j+1$ and $ab=2^j+1$. Thus \eqref{eq:scale} proves the assertion about the order of $D_j/F$ in Theorem~\ref{thm:main}. When $j$ grows with $n$ we must retain the factorial in the coefficient.

\begin{lemma}\label{lem:uniform}
Let $L=\log_2 N$. Uniformly for $4\le j\le2L$,
\begin{equation}\label{eq:uniform}
 \frac{D_j}{F}=\frac4{j!}\EE_0\!\left[(x)_{j+1}p_j^y\right]
 \asymp\frac{(N/2)^{j+1}}{j!}p_j^{N/2}.
\end{equation}
Moreover, $H\sim n^4 F(n-1)/4$. If
\[
 (q_1,q_2,q_3,q_4,q_5)=\left(\tfrac{15}{32},\tfrac7{16},\tfrac{27}{64},\tfrac{13}{32},\tfrac{51}{128}\right),
 \qquad (k_1,k_2,k_3,k_4,k_5)=(5,5,6,6,7),
\]
then $R_i/F\asymp n^{k_i}q_i^{n/2}$ and $\epsn=o(R_5)$.
\end{lemma}
\begin{proof}
Place the star in $X$, choose its centre, leaf set and orientation, and sum over $x$. Equation~\eqref{eq:symm} then gives the equality in \eqref{eq:uniform}. Write $u=y-N/2$. At a lattice point nearest the centre, the probability is bounded below by a positive constant independent of $n$, and $(x)_{j+1}/(N/2)^{j+1}=1+O(L^2/N)$. At any lattice point the probability is at most $C2^{-u^2}$, and
\[
 (x)_{j+1}/(N/2)^{j+1}\le\exp\bigl(2(j+1)|u|/N\bigr),\qquad p_j^u\le 2^{|u|}.
\]
These estimates give a uniformly summable majorant. Extracting ordered pairs and triples of points in the two terms of $H$ gives
\[
 H=N\sum_{a=0}^n\binom na\bigl((a)_2+(a)_3\bigr)2^{a(n-a)}.
\]
The weights $\binom na2^{a(n-a)}$ sum to $2F(n-1)$. Under the normalised weights, $a/n$ converges in probability to $1/2$ and is bounded by one. This proves the asymptotic formula for $H$. Applying \eqref{eq:scale} to each row of Table~\ref{tab:patterns} gives the stated estimates for $R_i$, with $k_i$ the largest support size in the row. Finally $q_5^3>1/16$, so $2^{-2n/3}=o(q_5^{n/2})$.
\end{proof}

\begin{corollary}\label{cor:layers}
For $0\le i\le4$,
\[
 P-\widehat P-\sum_{a=1}^{i}R_a\sim R_{i+1}.
\]
In particular, $P-\widehat P-R_1-R_2\sim\tfrac12 B_6(27)+30B_6(9,3)$.
\end{corollary}
\begin{proof}
Lemma~\ref{lem:uniform} gives $R_{i+1}=o(R_i)$ for $1\le i<5$. The result follows from \eqref{eq:full}.
\end{proof}

The two expansions have different starting points. The $D_j$ correct the three-layer count $F$ at each fixed order. The $R_i$ correct $\widehat P$, which already includes all stars and the adjustment for multiple representations. Thus the successive remainders in Corollary~\ref{cor:layers} refer to $P-\widehat P$, not to $P-M_r$. The asymptotic error estimate in \eqref{eq:full} specifies neither an explicit constant nor a threshold for $n$.

\subsection{Fixed-order remainders and preorders}
Set $K=\lceil L-\log_2 L\rceil$. If $j,\ell\le K$ or if $j,\ell>K$, then $(K-j)(K-\ell)\ge0$, whence $2^{-j\ell}\le2^{K^2-K(j+\ell)}$. Substituting this bound in \eqref{eq:W} and extending the sum to all $j,\ell$ yields
\begin{equation}\label{eq:two}
 W_K^++W_K^-\le 2NF(n-1)2^{K^2}(1+2^{-K})^n
 \le 2NF(n-1)2^{K^2}e^L.
\end{equation}
Since $e^L=N^{1/\ln 2}$ and $R_i=o(F(n-1))$, Proposition~\ref{prop:switch} and Lemma~\ref{lem:uniform} give
\begin{equation}\label{eq:middle}
 |P-M_K|=O\!\left(FN^4 2^{-N/2+K^2}\right).
\end{equation}

\begin{proof}[Proof of Theorem~\ref{thm:main}]
Fix $r\ge0$. For all sufficiently large $n$ we have $K>r+1$. By \eqref{eq:uniform} and the estimates for the first three terms,
\[
 \frac1F\sum_{j=r+2}^K D_j\le 2^{O(L^2)}p_{r+2}^{N/2}=o(D_{r+1}/F).
\]
Since $p_{r+1}>1/2$, the error in \eqref{eq:middle} is also $o(D_{r+1})$. Inserting both bounds into $P-M_r=(P-M_K)+\sum_{j=r+1}^K D_j$ gives $P-M_r\sim D_{r+1}$. In particular, $P\sim F$.

For a preorder $\preccurlyeq$, define $a\sim b$ if $a\preccurlyeq b$ and $b\preccurlyeq a$. The preorder induces a partial order on the equivalence classes. Conversely, a partition and a partial order on its blocks determine a unique preorder. With $\stir nj$ denoting a Stirling number of the second kind, this gives
\[
 T(n)-P(n)=\sum_{i=1}^{n-1}\stir n{n-i}P(n-i).
\]
Joining the points of each block by a tree gives a forest whose components recover the partition. Hence $\stir n{n-i}\le\binom{\binom n2}i$. From $P\sim F$ and \eqref{eq:gauss}, uniformly for $2\le i\le n-1$,
\[
 \frac{P(n-i)}{P(n-1)}\le C\sqrt{\frac{n}{n-i+1}}\,2^{-(i-1)(2n-i+5)/4}
 \le C\sqrt i\,2^{-(i-1)n/4}.
\]
Isolating the term $i=1$ and bounding the remaining terms by a geometric series gives
\begin{equation}\label{eq:gap}
 T(n)-P(n)=\binom n2 P(n-1)\bigl(1+O(n^2 2^{-n/4})\bigr)
 =O(Fn^2 2^{-N/2}).
\end{equation}
For every fixed $r$ this difference is $o(D_{r+1})$, which proves the theorem for $T$ as well.
\end{proof}

Ern\'e~\cite[Theorem~4.6]{erne} proved that $T(n)-P(n)\sim\binom n2 P(n-1)$. The leading term counts preorders with one equivalence class of size two and all other classes singletons. To match the precision of the untruncated formula, we must also bound the error in replacing $P(n-1)$ by $F(n-1)$. The next corollary follows from \eqref{eq:gap}, since $P(n-1)-F(n-1)\sim D_1(n-1)$ and $\tfrac12+\tfrac12\log_2(4/3)>\tfrac23$.

\begin{corollary}\label{cor:top}
Let $\widehat T(n)=\widehat P(n)+\binom n2 F(n-1)$. Then
\begin{equation}\label{eq:top}
 T(n)-P(n)=\binom n2 F(n-1)+O(\epsn),\qquad
 T(n)=\widehat T(n)+\sum_{i=1}^5R_i(n)+O(\epsn).
\end{equation}
Corollary~\ref{cor:layers} also holds with $T,\widehat T$ in place of $P,\widehat P$.
\end{corollary}

\subsection{Parity dependence and omissions from the three-layer count}
The right-hand side of \eqref{eq:gauss} is unchanged if $F$ is replaced by $P$ or $T$. For fixed $j\ge4$, equations~\eqref{eq:g} and~\eqref{eq:uniform} give
\begin{equation}\label{eq:coeff}
 \frac{D_j}{F}\sim \frac{2^{1-j}\sqrt{p_j}}{j!}\frac{C_n(p_j)}{C_n}\,n^{j+1}p_j^{n/2}.
\end{equation}
The first three terms satisfy
\begin{equation}\label{eq:first}
 \begin{aligned}
 \frac{D_1}{F}&\sim \frac{\sqrt3}{4}\frac{C_n(3/4)}{C_n}\,n^2(3/4)^{n/2},\\
 \frac{D_2}{F}&\sim \frac{\sqrt{5/8}}4\frac{C_n(5/8)}{C_n}\,n^3(5/8)^{n/2},\\
 \frac{D_3}{F}&\sim \left(\frac5{64}\frac{C_n(9/16)}{C_n}+\frac1{18}\right)n^4(3/4)^n.
 \end{aligned}
\end{equation}
Indeed, after division by $F$, the single edge and the two-leaf star contribute $2\EE_0[(x)_2p_1^y]$ and $2\EE_0[(x)_3p_2^y]$, respectively. In the third term, the configurations in one part contribute $\tfrac53\EE_0[(x)_4p_3^y]$, and those meeting both parts contribute $2(N)_4 3^{n-2}F(n-4)/F(n)$. The latter gives the coefficient $1/18$ by \eqref{eq:gauss} and $C_{n-4}=C_n$.

Substituting \eqref{eq:J} and Theorem~\ref{thm:main} into \eqref{eq:AJ} yields
\[
 J\sim 2NF(n-1)=o(D_1),\qquad A=P-F+J\sim D_1.
\]
The probability that a uniformly chosen poset in $\PP_n$ has no three-layer representation is therefore asymptotic to the right-hand side of the first line of \eqref{eq:first}. Among the posets with no such representation, almost all admit a representation with exactly one internal edge. Indeed, restrict the switching graph in the proof of Proposition~\ref{prop:switch} to standard representations and single-edge representations. The same fibre count shows that the number of posets admitting neither is $P-F-D_1+W_1^-+O(\epsn)$. Since $W_1^-\le2N(1+n)^2F(n-1)=o(D_2)$, this count is asymptotic to $D_2$ and hence is $o(D_1)$.

%% file: critical.tex
\sect{The change of sign of the truncation error}{The change of sign of the truncation error}\label{sec:critical}
Throughout this section $Z\in\{P,T\}$, $L=\log_2 N$ and $K=\lceil L-\log_2 L\rceil$. Equations~\eqref{eq:middle} and~\eqref{eq:gap} imply
\begin{equation}\label{eq:K}
 Z=M_K+O\!\left(FN^4 2^{-N/2+K^2}\right).
\end{equation}
For fixed $j$, the strict decrease of $p_j$ determines the relative sizes of successive corrections. As $j$ approaches $L$, the factorial and the powers of $N$ in \eqref{eq:uniform} also affect the ratio of consecutive terms.

\begin{proposition}[Remainders outside the critical window]\label{prop:outer}
The following asymptotic equivalences hold uniformly over the indicated integer ranges:
\begin{equation}\label{eq:outer}
 \begin{aligned}
 Z-M_r&\sim D_{r+1} &&(0\le r\le K-10),\\
 Z-M_r&\sim -D_r &&(K+10\le r\le 2L).
 \end{aligned}
\end{equation}
\end{proposition}
\begin{proof}
By \eqref{eq:uniform}, uniformly for $4\le j<j+1\le2L$,
\[
 \frac{D_{j+1}}{D_j}\asymp\frac{N}{j+1}
 \left(\frac{1+2^{-j-1}}{1+2^{-j}}\right)^{N/2}.
\]
First take $s=r+1\ge4$ and $d=K-s\ge9$. Using $L/2<N2^{-K}\le L$, $N/(2L)\ge2^{K-2}$ and $\ln(1+u)\ge u/2$ for $0\le u\le1$, we obtain
\[
 D_s/F\ge c\,2^{-N/2}\left(\frac N{2L}\right)^s\exp(N2^{-s}/4)
 \ge c\,2^{-N/2+(K-2)(K-d)+2^{d-3}L}.
\]
Since $(K-2)(K-d)\ge K^2-(d+2)L$ and $2^{d-3}-d-2\ge53$, the error in \eqref{eq:K} is uniformly $o(D_s)$. For $s<j\le K$, the inequality $p_j/p_s\le1-1/(2(2^s+1))$ gives
\[
 D_j/D_s\le C N^{j-s}\exp(-N2^{-s}/8)\le C2^{(d-2^{d-4})L}\le C2^{-23L}.
\]
The upper bound still tends to zero after summation over $s<j\le K$. The cases $r=0,1,2$ follow from Theorem~\ref{thm:main}.

For $K\le j<j+1\le2L$, using $\ln(1+u)-\ln(1+u/2)\le u/2$ gives
\[
 D_{j+1}/D_j\ge c(N/L)\exp(-L/4)\longrightarrow\infty.
\]
Hence $\sum_{j=K+1}^rD_j\sim D_r$ uniformly in the second range. Moreover,
\[
 D_{K+10}/F\ge c\,2^{-N/2}(N/(4L))^{K+10}
 \ge c\,2^{-N/2+(K-3)(K+10)}.
\]
As $7K-30-4L\to\infty$, the error in \eqref{eq:K} is $o(D_{K+10})$. The second equivalence now follows from $Z-M_r=Z-M_K-\sum_{j=K+1}^rD_j$.
\end{proof}

\begin{proposition}[Limit in the critical window]\label{prop:critical}
Suppose that along a subsequence the integers $r=r(n)$ satisfy $N/(2^{r+1}r)\to z$ with $1<z<2$. Then
\begin{equation}\label{eq:kernel}
 \frac{Z-M_r}{W_{r,r}}\longrightarrow
 \sum_{a,b\ge0}2^{-ab}z^{-a-b}\left[\left(\frac{z^2}{2}\right)^{a+b+1}-1\right].
\end{equation}
In particular, the remainder is eventually positive for $z>\sqrt2$ and eventually negative for $z<\sqrt2$. At $z=\sqrt2$ the limit is zero.
\end{proposition}
\begin{proof}
The hypothesis gives $r=L-\log_2 L+O(1)$. Write the two sizes in \eqref{eq:W} as $m,n-m$, and take the central range to be $|m-n/2|\le n^{3/5}$. Since $\sum_{j,\ell}\binom mj\binom{n-m}\ell=2^n$ for fixed $m$, the total contribution from outside this range, summed over all $j,\ell$, is at most $N2^{n^2/4-n^{6/5}+2n}$. In the central range both $\binom mr$ and $\binom{n-m}r$ are asymptotic to $(n/2)^r/r!$ uniformly in $m$. Thus
\begin{equation}\label{eq:Wrr}
 W_{r,r}\sim 2NF(n-1)\,2^{-r^2}\frac{(n/2)^{2r}}{(r!)^2}.
\end{equation}
As $n/(2r)=(z+o(1))2^r$, the ratio $W_{r,r}/F(n-1)$ is at least $2^{r^2-O(r)}$ and grows faster than any fixed power of $n$. By Lemma~\ref{lem:uniform} and \eqref{eq:gap}, each of $H,R_i,\epsn,T-P$ is $o(W_{r,r})$.

For fixed integers $s,t$, divide the summand of $W_{r+s,r+t}$ at $m$ by the corresponding summand of $W_{r,r}$. Uniformly in the central range,
\[
 \frac{\binom m{r+s}\binom{n-m}{r+t}}{\binom mr\binom{n-m}r}
 2^{-r(s+t)-st}\longrightarrow z^{s+t}2^{-st}.
\]
Choose $1<z_-<z<z_+<2$. For $s,t\ge1$, comparison of the factors in the binomial coefficients bounds the left-hand side by $z_+^{s+t}2^{-st}\le2(z_+/2)^{s+t}$ for sufficiently large $n$. For $s=-a,t=-b$ with $a,b\ge0$, the inequality $\binom m{r-a}/\binom mr\le(r/(m-r))^a$ gives the upper bound $z_-^{-a-b}$. We take binomial coefficients with out-of-range indices to be zero. Both majorants are summable. By dominated convergence and \eqref{eq:residual} the required limit is
\[
 \sum_{s,t\ge1}z^{s+t}2^{-st}-\sum_{a,b\ge0}z^{-a-b}2^{-ab}.
\]
Substituting $s=a+1$ and $t=b+1$ in the first sum gives \eqref{eq:kernel}. The bracketed factors all have the same sign, which changes at $z=\sqrt2$.
\end{proof}

\begin{proof}[Proof of Theorem~\ref{thm:cross}]
We first extend the sign criterion of Proposition~\ref{prop:critical} to every fixed limit $z>0$ other than $\sqrt2$. For $z\ge2$, the ratio $W_r^-/W_{r,r}$ remains bounded. In $W_r^+/W_{r,r}$ keep only the terms with $s=1$ and $1\le t\le m_0$. This lower bound tends to $\sum_{t=1}^{m_0}z^{1+t}2^{-t}$, which diverges as $m_0\to\infty$. For $0<z\le1$, the ratio $W_r^+/W_{r,r}$ remains bounded. Keeping the terms with $a=0$ and $0\le b\le m_0$ in $W_r^-/W_{r,r}$ gives a lower bound tending to $\sum_{b=0}^{m_0}z^{-b}$, which again diverges as $m_0\to\infty$. Equation~\eqref{eq:Wrr} and the subsequent error estimates apply in both cases.

Put $u_n=L-\log_2 L-3/2$. Proposition~\ref{prop:outer} and strict monotonicity of $M_r$ imply that $r_Z$ exists for sufficiently large $n$ and that $r_Z-u_n$ is bounded. Let $d$ be any subsequential limit of this difference. Since $r_Z/L\to1$, along the corresponding subsequence we have
\[
 \frac N{2^{r_Z+1}r_Z}\longrightarrow\sqrt2\,2^{-d},\qquad
 \frac N{2^{r_Z}(r_Z-1)}\longrightarrow\sqrt2\,2^{1-d}.
\]
If $d<0$, the first limit implies that eventually $Z>M_{r_Z}$. If $d>1$, the second implies that eventually $Z<M_{r_Z-1}$. Both contradict the definition of $r_Z$. All subsequential limits therefore lie in $[0,1]$, so the distance from $u_n$ to $[r_Z-1,r_Z]$ is $o(1)$. Project $u_n$ onto that interval and, if the projection is the left endpoint, increase it by $1/n$. The resulting number is $u_n+o(1)$ and its ceiling is exactly $r_Z$, as claimed in \eqref{eq:cross}.
\end{proof}

%% file: roots.tex
\sect{Prescribed maximal elements and two-root intersection moments}{Prescribed maximal elements and intersection moments}\label{sec:roots}
\subsection{Enumeration with a prescribed set of maximal elements}
Fix a nonempty set $B\subseteq V$ of size $k$. Let $h(N,k)$ be the number of partial orders on $V$ whose set of maximal elements is exactly $B$. By symmetry this number depends only on $N$ and $k$, so the total number with $k$ maximal elements is $\binom Nk h(N,k)$.

For a prescribed set of minimal elements and a fixed induced order on the remaining points, a Campo and Ern\'e~\cite{campo} derived recurrences and explicit formulae for the number of extensions in terms of down-set counts of subposets. Reversing the order and summing over all induced orders on $V\setminus B$ gives $h(N,k)$. We mark the set of maximal elements directly and derive an asymptotic expansion for this sum as $N\to\infty$ with $k$ fixed.

Call a nonempty set \emph{flat} if all its triangle sums vanish. Flatness depends only on the equivalence class in Lemma~\ref{lem:anchor}. Fix $b\in B$ and take the representative in which $b$ is isolated. Then $B$ is flat if and only if $B\setminus\{b\}$ is an antichain in the poset obtained by deleting $b$. The next bijection also follows from the description of maximal sets in a rotation class by Pach et al.~\cite[Propositions~3.10 and~3.12 and Lemma~3.13]{rotations}. We give a direct proof using integer potentials.

\begin{lemma}\label{lem:flat}
In each equivalence class, the map sending a partial order on $V$ to its set of maximal elements is a bijection from the poset representatives of the class to its nonempty flat sets. In particular, $h(N,k)$ is the number of classes in which $B$ is flat.
\end{lemma}
\begin{proof}
The maximal elements form an antichain and hence a flat set. Conversely, suppose $B$ is flat. Take a representative in which $b\in B$ is isolated, so that $B$ is an antichain. Let $U$ be the down-set generated by $B$ and take $h=\mathbf1_{V\setminus U}$. For $i\in U$ and $j\notin U$ the original entry $s_{ij}$ is zero or one, so its new value is $s_{ij}-1\in\{-1,0\}$. Entries within each part and all triangle sums are unchanged, so the new matrix still represents a partial order. The maximal elements in $U$ are precisely the points of $B$. Each point outside $U$ was incomparable with $b$ and now lies below it. Thus the maximal set is exactly $B$.

If two representatives have maximal set $B$, the potential taking one to the other is constant on $B$. For each $v$, the maximum $\max_{b'\in B}s_{vb'}$ is zero if $v\in B$ and one otherwise. Equality of these maxima in the two representatives forces the potential to be constant on all of $V$. This proves uniqueness.
\end{proof}

Let $\mathcal D_0$ be the family of standard representations and let $\mathcal D_3$ consist of the three types in Figure~\ref{fig:three}. For $j\ge1$, $j\ne3$, let $\mathcal D_j$ consist of the representations with internal graph $S_j$. With $D_0=F$, we have $|\mathcal D_j|=D_j(n)$. Let $D_{j,k}^*(n)$ count the members of $\mathcal D_j$ for which $B$ is flat. Define
\begin{equation}\label{eq:rho}
 \rho_k=2^{-k}\sum_{a=0}^k\binom ka\eta(a,k-a),\qquad
 \eta(a,b)=\begin{cases}1,&ab=0,\\2^{1-ab},&ab>0.\end{cases}
\end{equation}

\begin{theorem}\label{thm:marked}
For fixed integers $k\ge1$ and $r\ge0$,
\begin{equation}\label{eq:marked}
 h(N,k)-\sum_{j=0}^rD_{j,k}^*(n)\sim D_{r+1,k}^*(n)\sim\rho_kD_{r+1}(n).
\end{equation}
In particular, $h(N,k)/P(N-1)=\rho_k+O_k(N^{-1})$.
\end{theorem}
\begin{proof}
Take $\varphi$ to be the indicator that $B$ is flat. By Lemma~\ref{lem:flat} the left-hand side of \eqref{eq:weighted} equals $h(N,k)$. Put $s=K$. We have $|W_K^+(\varphi)-W_K^-(\varphi)|\le W_K^++W_K^-$, and the weighted contribution of each row of Table~\ref{tab:patterns} is at most its unweighted count. Equation~\eqref{eq:two} and the tail estimate in the proof of Theorem~\ref{thm:main} give
\[
 h(N,k)=\sum_{j=0}^{r+1}D_{j,k}^*(n)+O_r(D_{r+2}).
\]
Fix $j$ and consider each isomorphism type and placement of the internal graph in $\mathcal D_j$ separately. The support has bounded size, so by symmetry the proportion of representations for which $B$ meets the support is $O_{j,k}(N^{-1})$. The points outside the support are distributed as in \eqref{eq:B}. By the proof of Lemma~\ref{lem:gauss}, the expected absolute difference between the numbers of such points in the two parts is uniformly bounded. Conditional on $B$ avoiding the support, the probability that exactly $a$ of its points lie in the first part is therefore
\[
 2^{-k}\binom ka+O_{j,k}(N^{-1}).
\]
This follows by averaging the hypergeometric probability for given part sizes over those sizes. If the parts are unordered, choose either ordering with probability $1/2$.

If $B$ lies in one part, it is flat. If it meets both parts, its internal entries vanish, so flatness is equivalent to every row and every column of the corresponding rectangle being constant. Equivalently, the entire rectangle is constant. Because its entries are independent binary choices, the conditional probability of flatness is $\eta(a,k-a)$. Thus
\begin{equation}\label{eq:marked-layer}
 D_{j,k}^*/D_j=\rho_k+O_{j,k}(N^{-1})\qquad(j\ge0\text{ fixed}).
\end{equation}
Since $D_{r+2}=o(D_{r+1})$, this gives \eqref{eq:marked}. Applying \eqref{eq:marked-layer} at $j=0$ gives the last assertion.
\end{proof}

\subsection{Computing the marked terms}
The error in \eqref{eq:marked-layer} is too large to distinguish consecutive exponential scales. The partial sum on the left of \eqref{eq:marked} must therefore retain the full terms $D_{j,k}^*$. Summing according to the split of $B$ between the two parts gives
\begin{equation}\label{eq:D0star}
 D_{0,k}^*=\tfrac12\sum_{x+y=N}2^{xy}\sum_{a=0}^k\binom ka\binom{N-k}{x-a}\eta(a,k-a).
\end{equation}
For representations in $\mathcal D_j$, let $(U,W)$ range over the ordered pairs of posets induced on the two parts of the support, with one representative of each isomorphism type. Put $m=|U|+|W|$, write $a,b$ for the numbers of order ideals of $U,W$, and let $c_U,c_W$ be the orders of their automorphism groups. Mark subsets $I\subseteq U$ and $J\subseteq W$, and add $w,z$ further marked points, respectively, isolated in the internal graph. Require $|I|+|J|+w+z=k$. Let $C(I,J;w,z)$ count the fillings of the block between the two parts on these $m+w+z$ points in which every column is a down-set, every row is an up-set and the marked set is flat. For fixed $j,k$ this involves only matrices of bounded size. Write
\[
 S_l(A,B)=\sum_{u+v=l}\binom lu A^uB^v2^{uv}.
\]
The full marked term is
\begin{equation}\label{eq:marksum}
 \begin{aligned}
 D_{j,k}^*={}&\frac1{2\binom Nk}\sum_{(U,W)}\frac{(N)_m}{c_Uc_W}
 \sum_{I,J,w,z}\binom{N-m}w\binom{N-m-w}z\\[-2pt]
 &\hspace{21mm}{}\cdot C(I,J;w,z)\,S_{N-m-w-z}(a2^w,b2^z).
 \end{aligned}
\end{equation}
The sum is restricted to $m+w+z\le N$. To see this, first sum over all $k$-element marked sets and then divide by $\binom Nk$ by symmetry. Labelling the support gives $(N)_m/(c_Uc_W)$ choices, and the two binomial coefficients select the additional marked points. Each unmarked point of $Y$ outside the support admits a down-set on $U$ and arbitrary entries against the $w$ additional marked points in $X$, giving $a2^w$ choices. The other part gives $b2^z$ choices per point. The remaining free rectangle contributes $2^{uv}$, and we divide by two for interchange of the parts. For fixed $j,k$ only the length of the binomial sum grows with $n$.

\begin{corollary}\label{cor:firstorder}
For fixed $k$,
\begin{equation}\label{eq:sigma}
 \frac{h(N,k)}{P(N-1)}=\rho_k+\frac{\sigma_k}{N}+O_k(N^{-2}),\qquad
 \sigma_k=2^{-k-1}\sum_{a=0}^k\binom ka\eta(a,k-a)\bigl(k-(2a-k)^2\bigr).
\end{equation}
\end{corollary}
\begin{proof}
By Theorems~\ref{thm:main} and~\ref{thm:marked}, the difference between the left-hand side and $D_{0,k}^*/F$ is $O(D_1/F)$, which decays faster than every fixed negative power of $N$. In \eqref{eq:D0star}, conditional on $x$, the probability of the split $(a,k-a)$ is $\binom ka(x)_a(y)_{k-a}/(N)_k$. Write $x=N/2+u$. Expanding the factors for $|u|\le N^{1/10}$ gives
\[
 \frac{(x)_a(y)_{k-a}}{(N)_k}=2^{-k}\left[1+\frac{4(2a-k)u+k-(2a-k)^2}{2N}
 +O_k\left(\frac{1+u^2}{N^2}\right)\right].
\]
The weights in \eqref{eq:symm} are symmetric in $u$ and have bounded second moment. The contribution from outside the central interval is negligible by the proof of Lemma~\ref{lem:gauss}. Averaging cancels the term linear in $u$ and gives the stated coefficient.
\end{proof}

\subsection{Two-root intersection moments and deletion}
Distinguish an ordered pair $(a,b)$ of distinct labels, called the \emph{roots}. Within a given equivalence class let $\phi_i$ count flat sets of size $i$, let $d_i(a)$ count those containing $a$, and let $e_i(a,b)$ count those containing both roots. The notation $[\cdot]_m$ means that we first average over the specified labels, chosen uniformly without replacement, and then sum over the $P(m-1)$ equivalence classes on $m$ labels. Put $g_i=[\phi_i]_N=\binom Ni h(N,i)$ and $X_*=\sum_{i\ge1}\phi_i$.

For an ordered pair $(I,J)$ of flat sets in the same class with $|I|=i$ and $|J|=j$, put $u=|I\cap J|$. Denote the sums of $u$ and $u(u-1)$ over all such pairs and all classes by $U_{ij}^{(N)}$ and $V_{ij}^{(N)}$, respectively. We omit the superscript when the number of labels is clear.

\begin{proposition}[Two roots and deletion]\label{prop:delete}
For $1\le i,j\le N-1$,
\begin{align}
 N(N-1)[e_i(a,b)e_j(a,b)]_N&=V_{ij},\label{eq:V}\\
 N(N-1)[X_*d_i(a)d_j(a)]_{N-1}&=(N+1-i-j)U_{ij}+V_{ij}.\label{eq:delete}
\end{align}
In particular, for $N\ge4$,
\begin{equation}\label{eq:V33}
 V_{33}=2Ng_3+16g_4.
\end{equation}
\end{proposition}
\begin{proof}
There are $u(u-1)$ ways to choose the two roots in $I\cap J$. Choosing the roots first and then counting the pairs of flat sets gives \eqref{eq:V}. If instead we choose $a$ in the intersection and a point $b$ to delete outside the union, the number of choices is
\[
 u(N-i-j+u)=(N+1-i-j)u+u(u-1).
\]
Conversely, fix $b$ and the class obtained after deleting it. By Lemma~\ref{lem:anchor}, recovering the original class amounts to choosing a poset representative of the class on the remaining $N-1$ labels and adjoining $b$ as an isolated point. Lemma~\ref{lem:flat} gives $X_*$ choices. Deleting $b$ preserves flatness of $I$ and $J$, proving \eqref{eq:delete}.

For $i=j=3$, identical triples contribute $6g_3$. Distinct triples meeting in two points have a four-element union. The alternating sum of its four triangle sums vanishes, and each sum lies in $\{0,\pm1\}$. Thus the number $y$ of flat triples in a four-element set can only be $0,2$ or $4$. Since $y(y-1)=y+8\mathbf1_{y=4}$, the contribution from distinct triples is $2((N-3)g_3+8g_4)$. Adding the two contributions gives \eqref{eq:V33}.
\end{proof}

\subsection{Points incomparable with a fixed point in a random poset}
\begin{corollary}\label{cor:inc}
Choose a poset uniformly from $\PP_n$. Let $D$ count the other points incomparable with a fixed point and put $Y_n=D/(n-1)$. As $n\to\infty$,
\begin{equation}\label{eq:moment}
 \EE Y_n=\frac58-\frac{3}{8N}+O(N^{-2}),\qquad
 \operatorname{Var}(Y_n)=\frac1{64}+\frac1{8N}+O(N^{-2}).
\end{equation}
Moreover, writing $\delta_c$ for unit point mass at $c$, we have
\[
 Y_n\xrightarrow{\mathrm d}\tfrac12\delta_{1/2}+\tfrac12\delta_{3/4}.
\]
\end{corollary}
\begin{proof}
Use $a=o$ as the isolated point and $b$ as the fixed point. Then $D=e_3(a,b)$. By symmetry we may average over $a,b$. Write $a_k=h(N,k)/P(n)$. Each flat triple contains six ordered pairs of roots, so $\EE Y_n=a_3$. Equations~\eqref{eq:V} and~\eqref{eq:V33} give
\[
 \EE Y_n^2=\frac{2N\binom N3a_3+16\binom N4a_4}{N(N-1)(N-2)^2}
 =\frac{Na_3+2(N-3)a_4}{3(N-2)}.
\]
Substituting $(\rho_3,\sigma_3)=(5/8,-3/8)$ and $(\rho_4,\sigma_4)=(19/64,-21/32)$ from \eqref{eq:sigma} gives $\EE Y_n^2=13/32-11/(32N)+O(N^{-2})$. Subtracting $(\EE Y_n)^2$ gives the variance.

For convergence in distribution, first sample a standard representation uniformly and then take its underlying poset. By \eqref{eq:AJ}, for any event defined on posets the two counts differ by at most $A+J=o(P)$. Since $F\sim P$, the probabilities under the two sampling rules differ by $o(1)$.

By Lemma~\ref{lem:gauss} and symmetry, the probabilities that the roots lie in the same part and in different parts both tend to $1/2$. If the roots are in the same part, every third point in that part forms a flat triple with them. A point in the other part does so precisely when two independent entries agree, an event of probability $1/2$. As the proportions of points in both parts converge in probability to $1/2$, the law of large numbers gives $Y_n\to3/4$ in probability in this case. If the roots lie in different parts, condition on the entry between them. For each third point, flatness requires a separate independent entry to agree with that entry. Thus $Y_n\to1/2$ in probability in this case. Combining the two conditional limits gives the stated distribution.
\end{proof}

%% file: references.tex
\par\bigskip
\noindent\textbf{Acknowledgements.}\enspace I thank my supervisor for revising the arguments concerning the three-layer expansion, the centre switch and the critical truncation order.
\par\medskip
\noindent\textbf{Use of artificial intelligence.}\enspace I used OpenAI's ChatGPT and Codex to assist with mathematical derivations, computational checks and the preparation and editing of the text.\par
\phantomsection

%% file: main.bbl
\addcontentsline{toc}{section}{References}
\begin{thebibliography}{99}
\markboth{\refname}{\refname}
\small\setlength{\itemsep}{5pt plus 1pt}\setlength{\parskip}{0pt}
\interlinepenalty=10000
\rightskip=0pt plus 1.6em
\bibitem{chatterji} S. D. Chatterji. The number of topologies on $n$ points. Manuscript, University of Copenhagen, 1966. \href{https://oeis.org/A000798/a000798_10.pdf}{Facsimile, OEIS A000798}.
\bibitem{kr70} D. J. Kleitman and B. L. Rothschild. The number of finite topologies. \emph{Proceedings of the American Mathematical Society} \textbf{25} (1970), 276--282. \href{https://doi.org/10.1090/S0002-9939-1970-0253944-9}{doi:10.1090/S0002-9939-1970-0253944-9}.
\bibitem{kr} D. J. Kleitman and B. L. Rothschild. Asymptotic enumeration of partial orders on a finite set. \emph{Transactions of the American Mathematical Society} \textbf{205} (1975), 205--220. \href{https://doi.org/10.1090/S0002-9947-1975-0369090-9}{doi:10.1090/S0002-9947-1975-0369090-9}.
\bibitem{davison} J. L. Davison. Asymptotic enumeration of partial orders. \emph{Congressus Numerantium} \textbf{53} (1986), 277--286. \href{https://zbmath.org/0626.06003}{Zbl 0626.06003}.
\bibitem{bps} G. Brightwell, H.-J. Pr\"omel and A. Steger. The average number of linear extensions of a partial order. \emph{Journal of Combinatorial Theory, Series A} \textbf{73} (1996), 193--206. \href{https://doi.org/10.1016/S0097-3165(96)80001-X}{doi:10.1016/S0097-3165(96)80001-X}.
\bibitem{bl} G. Brightwell and M. Luczak. The mathematics of causal sets. In \emph{Recent Trends in Combinatorics}, Springer, 2016, 339--365. \href{https://doi.org/10.1007/978-3-319-24298-9_15}{doi:10.1007/978-3-319-24298-9\_15}. \href{https://arxiv.org/pdf/1510.05612\#page=24}{arXiv:1510.05612, p.~24}.
\bibitem{jpp} M. Jenssen, W. Perkins and A. Potukuchi. On the evolution of structure in triangle-free graphs. \emph{Advances in Mathematics} \textbf{480}, Part B (2025), 110499. \href{https://doi.org/10.1016/j.aim.2025.110499}{doi:10.1016/j.aim.2025.110499}. \href{https://arxiv.org/abs/2312.09202v2}{arXiv:2312.09202v2}.
\bibitem{jmp} M. Jenssen, A. Malekshahian and J. Park. On Dedekind's problem, a sparse version of Sperner's theorem, and antichains of a given size in the Boolean lattice. \emph{Journal of the London Mathematical Society} (2) \textbf{114} (2026), e70624. \href{https://doi.org/10.1112/jlms.70624}{doi:10.1112/jlms.70624}. \href{https://arxiv.org/abs/2411.03400v2}{arXiv:2411.03400v2}.
\bibitem{rotations} P. P. Pach, M. Pinsker, A. Pongr\'acz and C. Szab\'o. A new operation on partially ordered sets. \emph{Journal of Combinatorial Theory, Series A} \textbf{120} (2013), 1450--1462. \href{https://doi.org/10.1016/j.jcta.2013.04.003}{doi:10.1016/j.jcta.2013.04.003}. \href{https://arxiv.org/abs/1208.3504}{arXiv:1208.3504}.
\bibitem{fosu} V. Falgas-Ravry, K. O'Connell, J. Str\"omberg and A. Uzzell. Multicolour containers and the entropy of decorated graph limits. Preprint, 2016. \href{https://arxiv.org/abs/1607.08152v1}{arXiv:1607.08152v1}.
\bibitem{fou} V. Falgas-Ravry, K. O'Connell and A. Uzzell. Multicolor containers, extremal entropy, and counting. \emph{Random Structures \& Algorithms} \textbf{54} (2019), 676--720. \href{https://doi.org/10.1002/rsa.20777}{doi:10.1002/rsa.20777}. \href{https://arxiv.org/abs/1801.05195v1}{arXiv:1801.05195v1}.
\bibitem{terry} C. Terry. Structure and enumeration theorems for hereditary properties in finite relational languages. \emph{Annals of Pure and Applied Logic} \textbf{169} (2018), 413--449. \href{https://doi.org/10.1016/j.apal.2018.01.002}{doi:10.1016/j.apal.2018.01.002}. \href{https://arxiv.org/abs/1607.04902v2}{arXiv:1607.04902v2}.
\bibitem{balogh-morris-samotij} J. Balogh, R. Morris and W. Samotij. Independent sets in hypergraphs. \emph{Journal of the American Mathematical Society} \textbf{28} (2015), 669--709. \href{https://doi.org/10.1090/S0894-0347-2014-00816-X}{doi:10.1090/S0894-0347-2014-00816-X}. \href{https://arxiv.org/abs/1204.6530}{arXiv:1204.6530}.
\bibitem{saxton-thomason} D. Saxton and A. Thomason. Hypergraph containers. \emph{Inventiones Mathematicae} \textbf{201} (2015), 925--992. \href{https://doi.org/10.1007/s00222-014-0562-8}{doi:10.1007/s00222-014-0562-8}. \href{https://arxiv.org/abs/1204.6595v3}{arXiv:1204.6595v3}.
\bibitem{bms-survey} J. Balogh, R. Morris and W. Samotij. The method of hypergraph containers. In \emph{Proceedings of the International Congress of Mathematicians, Rio de Janeiro 2018}, vol.~IV, World Scientific, 2019, 3059--3092. \href{https://doi.org/10.1142/9789813272880_0172}{doi:10.1142/9789813272880\_0172}. \href{https://arxiv.org/abs/1801.04584v1}{arXiv:1801.04584v1}.
\bibitem{erne} M. Ern\'e. Struktur- und Anzahlformeln f\"ur Topologien auf endlichen Mengen. \emph{Manuscripta Mathematica} \textbf{11} (1974), 221--259. \href{https://doi.org/10.1007/BF01173716}{doi:10.1007/BF01173716}. \href{https://oeis.org/A006056/a006056.pdf\#page=17}{Facsimile, OEIS A006056}.
\bibitem{campo} F. a Campo and M. Ern\'e. Exponential functions of finite posets and the number of extensions with a fixed set of minimal points. \emph{Journal of Combinatorial Mathematics and Combinatorial Computing} \href{https://combinatorialpress.com/jcmcc-articles/volume-110/exponential-functions-of-finite-posets-and-the-number-of-extensions-with-a-fixed-set-of-minimal-points/}{\textbf{110} (2019), 125--156}. \href{https://arxiv.org/abs/1802.01419}{arXiv:1802.01419}.
\end{thebibliography}
